\documentclass[pdflatex,sn-mathphys-ay]{sn-jnl}

\usepackage{graphicx}%
\usepackage{multirow}%
\usepackage{amsmath,amssymb,amsfonts}%
\usepackage{amsthm}%
\usepackage{mathrsfs}%
\usepackage[title]{appendix}%
\usepackage{xcolor}%
\usepackage{textcomp}%
\usepackage{manyfoot}%
\usepackage{booktabs}%
\usepackage{algorithm}%
\usepackage{algorithmicx}%
\usepackage{algpseudocode}%
\usepackage{listings}%

\usepackage{pgfplots}
\pgfplotsset{compat=1.18}

\usepackage{tikz}

\usetikzlibrary{
    arrows.meta,
    positioning,
    shapes.geometric,
    calc
}

\definecolor{darkorange}{rgb}{1.0, 0.45, 0.0}

\usepackage{comment}

\usepackage{multirow}

\usepackage{subcaption}

\usepackage{soul}
\soulregister\cite7
\soulregister\ref7
\soulregister\eqref7
\soulregister\pageref7

\usepackage{cases}

\usepackage{mathabx}

\usepackage{bm}

\DeclareMathOperator*{\opt}{opt}

\theoremstyle{thmstyleone}%
\theoremstyle{thmstyletwo}%
\newtheorem{example}{Example}%

\theoremstyle{thmstylethree}%

\begin{document}

\title[A survey on bounding techniques for stochastic optimization problems]{A survey on bounding techniques for stochastic optimization problems}

\author*[1]{\fnm{Francesca} \sur{Maggioni}}\email{francesca.maggioni@unibg.it}

\author[1]{\fnm{Andrea} \sur{Spinelli}}\email{andrea.spinelli@unibg.it}

\affil[1]{\orgdiv{Department of Management, Information and Production Engineering}, \orgname{University of Bergamo}, \orgaddress{\street{Viale G. Marconi 5}, \city{Dalmine}, \postcode{24044}, \country{Italy}}}

\abstract{Stochastic programming is one of the main mathematical optimization frameworks for modeling and solving decision-making problems under uncertainty. The computational complexity of such problems, however, often poses significant challenges, particularly when dealing with large-scale instances involving multiple stages and a large number of scenarios. In this context, several approximation techniques have been developed to provide lower and upper bounds on the optimal objective value, thereby enabling the assessment of the quality of approximate solutions without necessarily solving the original problem to optimality. In this paper, we review and discuss the main bounding techniques for stochastic optimization problems, considering both two-stage and multi-stage formulations. We first examine approaches based on functional and distributional approximations, highlighting their connections with the generalized moment problem. We then consider bounding techniques based on scenario grouping, examining their theoretical foundations and practical implementation. The main methods are illustrated through numerical examples and a computational study on  a multi-stage stochastic inventory management problem. Finally, we discuss recent methodological developments, including extensions to stochastic programming with decision-dependent uncertainty and multi-horizon stochastic optimization, as well as the integration of bounding techniques with decomposition algorithms.}


\maketitle

\section{Introduction} \label{sec_intro}

\textit{Stochastic programming} (see, e.g., \cite{KallWall1994,BirLou2011,shapiro2021lectures}) is a widely adopted framework for modeling optimization problems under uncertainty. Its applications span a wide range of fields, including finance (see, e.g., \cite{consigli2026asset}), energy planning (see, e.g., \cite{pereira1991multi}), and transportation and logistics (see, e.g., \cite{SpiBezJabMag2025}).

In this framework, decisions are made at different stages as information about uncertain parameters becomes available. Depending on the number of decision stages, one distinguishes between \textit{two-stage} and \textit{multi-stage} stochastic programs. A key assumption in classical stochastic programming is that the probability distribution of the uncertain parameters is known to the decision-maker. In practice, this distribution is often represented by a finite set of scenarios, each characterized by a possible realization of the underlying uncertainty and an associated probability of occurrence.

One of the main challenges when dealing with stochastic programming problems lies in their computational complexity, which can increase significantly with the number of scenarios and decision stages. Indeed, solving these problems to optimality can be prohibitively time-consuming, or even computationally intractable, despite the use of decomposition methods (see, e.g., \cite{Ruszczyski1997}). Consequently, a substantial body of research in stochastic programming has focused on the development of bounding and approximation techniques that provide lower and upper bounds on the optimal objective value, thereby enabling the assessment of the quality of approximate solutions without necessarily solving the original problem to optimality.

The development of bounding techniques in stochastic programming has evolved alongside advances in mathematical modeling and computational capabilities. Early contributions focused primarily on analytical approaches for deriving lower and upper bounds through \textit{generalized moment problems} (see, e.g., \cite{frauendorfer1988solving,birge1989sublinear,EdirisingheZiemba1992}). These approaches exploit structural properties of stochastic optimization problems to establish theoretically guaranteed bounds. According to the classification proposed in \cite{Edirisinghe1999}, two main classes of approximation techniques relying on generalized moment problems can be identified: \textit{distributional approximation}, which replaces the original probability distribution with a suitable alternative distribution, and \textit{functional approximation}, which replaces the original recourse function with simpler functions that bound it from below or above. Both approaches aim to obtain tractable reformulations that provide guaranteed bounds on the expected recourse cost. Further advances in distributional bounding techniques have been achieved by exploiting barycentric approximations and stochastic dominance principles (see, e.g., \cite{Kuhn2005,MagPfl2019}).

As computational capabilities improved, increasing attention was devoted to scenario-based formulations and decomposition techniques. In particular, \textit{scenario grouping decomposition} approaches provide bounds on the optimal objective value by partitioning the scenario set into subsets and solving a collection of subproblems associated with the resulting groups. This idea dates back to \cite{Birge1982}, where the concept of pair subproblems was introduced for two-stage stochastic programs, and was further developed in \cite{SandikciKongSchaefer2013} through groups of scenarios. The extension to the multi-stage setting was first proposed in \cite{MagAllBer2014} for linear programs, while \cite{MagAllBer2016} introduced scenario group subproblems for multi-stage linear and mixed-integer stochastic programs, providing monotonic chains of lower bounds. Building on this approach, \cite{MagPfl2016} introduced the \textit{refinement chain} framework, in which a sequence of increasingly refined scenario partitions provides a hierarchical representation of uncertainty and a corresponding sequence of bounds on the optimal objective value.

More recent developments have addressed increasingly large and complex stochastic optimization problems, including multi-stage and multi-horizon formulations, where the exponential growth of scenario trees and the associated computational burden make the derivation of lower and upper bounds particularly challenging (see, e.g., \cite{BayMagFacYan2024,micheli2026boundsmultihorizonstochasticoptimization}). Further research has extended bounding techniques to stochastic programs involving decision-dependent uncertainty (see \cite{MagRomSpi2026}), as well as investigated their integration with decomposition approaches for solving large-scale optimization problems (see \cite{hewitt2026novellshapedrefinementchain}).

A common feature of all the approaches discussed so far is that they provide \textit{guaranteed bounds}, i.e., bounds whose validity is established theoretically. In contrast, \textit{probabilistic bounds} provide guarantees that hold with a prescribed level of confidence. The latter have received particular attention in the robust optimization literature, where sampling-based and randomized approximation techniques have been investigated (see, e.g., \cite{bertsimas2021probabilistic,MaggioniDabbenePflug2025}). The present survey focuses exclusively on guaranteed bounding techniques for stochastic programming problems.

The preceding discussion highlights the variety of methodological approaches that have been developed to derive bounds for stochastic programming problems. The aim of this survey is to provide a unified and accessible overview of the main bounding techniques, with particular emphasis on their theoretical foundations and computational implications. The different approaches are presented within a common notational framework, and their underlying methodological ideas are illustrated through examples showing how the corresponding bounds can be constructed and interpreted. The survey also provides a computational comparison of the different bounding techniques through a representative  stochastic optimization problem, allowing their relative strengths and limitations to be analyzed. Finally, this work also discusses recent methodological developments and identifies directions for future research. A complementary perspective on bounding and approximation techniques in stochastic programming can be found in \cite{NarMagWal2023}.

The remainder of this paper is organized as follows. Section \ref{sec_notation} introduces the notation and mathematical formulation of two-stage stochastic programming problems. Section \ref{sec_bounds_distr_funct} discusses bounds based on distributional and functional approximations within the framework of generalized moment problems. Section \ref{sec_scenario_grouping} focuses on scenario grouping techniques, while Section \ref{sec_multistage_bounds} extends the discussion to multi-stage stochastic programming problems. Section \ref{sec_numerical_example} presents computational experiments on a multi-stage stochastic inventory management problem to illustrate and compare the performance of the different bounding techniques. Further methodological developments are discussed in Section \ref{sec_further_developments}. Finally, Section \ref{sec_conclusions} provides concluding remarks and outlines directions for future research.

\subsection{Notation} \label{sec_notation}
To introduce the main mathematical notation adopted throughout this survey, we consider a two-stage stochastic linear programming problem, which can be formulated as follows (see, e.g., \cite{BirLou2011}):
\begin{subequations} \label{eq:two_stage_problem}
\begin{align}
    \min_{\bm x} & \quad \bm c^\top \bm x +\mathbb{E}_P\left[\mathcal{Q}(\bm x, \bm \xi) \right] \label{eq:obj_two_stage_problem} \\
    \text{s.t.} & \quad \bm A \bm x = \bm b \label{eq:constr1_two_stage_problem}\\
    & \quad \bm x\geq \bm 0, \label{eq:constr2_two_stage_problem}
\end{align}
\end{subequations}
where the \textit{recourse function} $\mathcal{Q}(\bm x,\bm \xi)$ is defined as the optimal value of the following \textit{recourse problem}:
\begin{subequations} \label{eq:second_stage_problem}
\begin{align}
    \mathcal{Q}(\bm x,\bm \xi):= \min_{\bm y} & \quad \bm q(\bm \xi)^{\top} \bm y \label{eq:obj_second_stage_problem} \\
    \text{s.t.} & \quad \bm W \bm y +\bm T(\bm \xi) \bm x = \bm h(\bm \xi) \label{eq:constr1_second_stage_problem}\\
    & \quad \bm y\geq \bm 0. \label{eq:constr2_second_stage_problem}
\end{align}
\end{subequations}

Here, uncertainty is represented by the random vector $\bm \xi$ with support $\Xi \subseteq \mathbb{R}^K$ and probability distribution $P:\mathcal{A}\to[0,1]$, where $\mathcal{A}$ is a $\sigma$-algebra on $\Xi$. The vector $\bm x$ denotes the \textit{first-stage decisions}, which must be made before the realization of $\bm \xi$ is observed, while $\bm c$ represents the corresponding deterministic cost coefficients. The matrix $\bm A$ and the vector $\bm b$ define the deterministic first-stage constraints and, consequently, the first-stage feasible set $\mathcal{X}:=\{\bm x\geq \bm 0\mid \bm A\bm x=\bm b\}$. The recourse function $\mathcal{Q}(\bm x,\bm \xi)$ represents the optimal second-stage cost for a given first-stage decision $\bm x$ and a given realization of $\bm \xi$. The vector $\bm y$ denotes the \textit{second-stage decisions}, also referred to as \textit{recourse decisions}, which are made after the realization of $\bm \xi$ becomes known. The vector $\bm q(\bm \xi)$ specifies the second-stage cost coefficients, while $\bm T(\bm \xi)$ and $\bm h(\bm \xi)$ represent the technology matrix and the right-hand side of the recourse constraints \eqref{eq:constr1_second_stage_problem}, respectively. The matrix $\bm W$ is the deterministic recourse matrix, corresponding to the case of a \textit{stochastic program with fixed recourse}. Finally, let $v^*$ denote the optimal objective value of problem \eqref{eq:two_stage_problem}.

Problem \eqref{eq:two_stage_problem} adopts a \textit{risk-neutral} formulation, in which uncertainty is accounted for through the expectation $\mathbb{E}_P[\cdot]$ with respect to the probability distribution $P$. More general formulations may incorporate risk measures to explicitly account for risk aversion (see, e.g., \cite{DenRus2024}).

\section{Bounds based on distributional and functional approximations} \label{sec_bounds_distr_funct}

In a two-stage stochastic programming problem, evaluating the expected recourse cost associated with a given first-stage solution $\bm x_0$ requires computing the expectation of the corresponding recourse function with respect to the probability distribution of the uncertain parameters, i.e.:
\begin{equation*}
    Q(\bm x_0):=\mathbb{E}_P\left[\mathcal{Q}(\bm x_0, \bm \xi)\right] = \int_{\Xi}\mathcal{Q}(\bm x_0, \bm \xi)P\left(d\bm \xi\right).
\end{equation*}
In general, this expectation cannot be evaluated exactly, except in special cases where the recourse function $\mathcal{Q}(\bm x_0,\bm \xi)$ and the probability distribution $P$ have a sufficiently simple structure. This motivates the development of bounding and approximation schemes.

In this section, we discuss bounding techniques based on distributional and functional approximations. Section \ref{sec_generalized_moment_problem} reviews the generalized moment problem, which provides the theoretical foundation for these techniques. Distributional approximation schemes are then presented in Section \ref{sec_distributional_approximation}, followed by functional approximation approaches in Section \ref{sec_functional_approximation}, highlighting the connections between the two methodologies.

\subsection{The Generalized Moment Problem} \label{sec_generalized_moment_problem}

The theoretical foundation of bounds based on distributional and functional approximation can be traced back to the {generalized moment problem} (see, e.g., \cite{kemperman1968general}). This problem consists of optimizing the expectation of a given function over a class of probability distributions satisfying prescribed generalized moment conditions. Formally, let $(\Xi,\mathcal{A})$ be a measurable space, let $f:\Xi\to\mathbb{R}$ and $g_i:\Xi\to\mathbb{R}$, $i\in\mathcal{I}$, be measurable functions, where $\mathcal{I}$ is a finite index set. Moreover, denote by 
$m_i\in\mathbb{R}$, $i\in\mathcal{I}$, the prescribed generalized moments. The generalized moment problem seeks a probability distribution $Z^*$ on $(\Xi,\mathcal{A})$ solving:
\begin{subequations} \label{eq:generalized_moment_problem}
\begin{align}
    \opt_{Z} & \quad \mathbb{E}_Z \left[f(\bm \xi)\right] \label{eq:obj_generalized_moment_problem} \\
    \text{s.t.} & \quad \mathbb{E}_{Z} \left[g_i(\bm\xi)\right]=m_i \qquad \forall i \in \mathcal{I}, \label{eq:constr_generalized_moment_problem}
\end{align}
\end{subequations}
where the optimization direction in \eqref{eq:obj_generalized_moment_problem} can be either minimization or maximization. The functions $\{g_i\}_{i\in\mathcal{I}}$ are referred to as \emph{generalized moment functions}. The underlying idea is that, although the probability distribution of the uncertain parameter $\bm\xi$ may not be completely specified, some information about its generalized moments is available. This information defines the following \emph{ambiguity set} of probability distributions (see, e.g., \cite{RahMeh2022}):
\begin{equation} \label{eq:ambiguity_set}
    \mathcal{P}:= \left\{Z\in\mathcal{M}_1(\Xi,\mathcal{A})\;\middle|\; \mathbb{E}_{Z}\left[g_i(\bm\xi)\right]=m_i, \ \forall i\in\mathcal{I}\right\},
\end{equation}
where $\mathcal{M}_1(\Xi,\mathcal{A})$ denotes the set of all probability measures on $(\Xi,\mathcal{A})$. Thus, problem \eqref{eq:generalized_moment_problem} searches within $\mathcal{P}$ for a probability distribution that minimizes or maximizes the expected value of $f$.

The generalized moment problem \eqref{eq:generalized_moment_problem} is an optimization problem over probability distributions and is, in general, infinite-dimensional, which makes its direct solution challenging. However, under suitable assumptions, it admits a finite-dimensional representation. In particular, when $\Xi$ is compact, $f$ and $g_i$, $i\in\mathcal{I}$, are continuous, and 
$\mathcal{P}$ is nonempty, there exists an optimal distribution $Z^*$, commonly referred to as an \textit{extremal distribution}, whose support consists of at most $\lvert\mathcal{I}\rvert+1$ points in $\Xi$ (see, e.g., \cite{kemperman1968general,Karr1983}). Hence, even if $\mathcal{P}$ contains both continuous and discrete probability distributions, an extremal distribution solving \eqref{eq:generalized_moment_problem} can be chosen to have discrete support. This property plays a fundamental role in the construction of tractable bounds.

The following example illustrates the generalized moment problem and the discrete nature of its extremal distribution.

\begin{example} \label{example_generalized}
Consider $\Xi=[0,1]$ and the following generalized moment problem:
\begin{align*}
    \max_{Z} & \quad \mathbb{E}_Z [\xi^3] \\
    \text{s.t.} & \quad \mathbb{E}_{Z}[\xi]=\mu.
\end{align*}

The objective is to maximize the expectation of $f(\xi)=\xi^3$ over all probability distributions supported on $[0,1]$ with prescribed mean $\mu$. Illustrative examples of probability distributions satisfying these conditions are depicted in the left panel of Figure \ref{fig:generalized_moment_example}.

Since $\xi^3 \leq \xi$ for every $\xi \in [0,1]$, the monotonicity of the expectation implies that:
\begin{equation*}
    \mathbb{E}_{Z}[\xi^3] \leq \mathbb{E}_{Z}[\xi] = \mu.
\end{equation*}
Therefore, $\mu$ provides an upper bound on the optimal objective value. To show that this bound is attainable, consider the Bernoulli distribution $Z^*_{\max}$ concentrated at the endpoints of the interval, with probabilities:
\begin{equation*}
    Z^*_{\max}(\xi=0)=1-\mu, \qquad Z^*_{\max}(\xi=1)=\mu.
\end{equation*}
Equivalently,
\begin{equation*}
    Z^*_{\max}=(1-\mu)\delta_{0}+\mu\delta_1,
\end{equation*}
where $\delta_s$ denotes the Dirac distribution concentrated at $\xi=s$ (see the right panel of Figure \ref{fig:generalized_moment_example}, solid line). This distribution satisfies:
\begin{equation*}
    \mathbb{E}_{Z^*_{\max}}[\xi] =(1-\mu)\cdot 0+\mu\cdot 1=\mu,
\end{equation*}
and is therefore feasible. Moreover, it holds that:
\begin{equation*}
    \mathbb{E}_{Z^*_{\max}}[\xi^3] =(1-\mu)\cdot 0^3+\mu\cdot 1^3 =\mu.
\end{equation*}
Hence, $Z^*_{\max}$ attains the upper bound and is therefore a maximizing extremal distribution, with optimal objective value equal to $\mu$.

Consider now the minimization of the same objective function $f(\xi)=\xi^3$ over the same ambiguity set $\mathcal{P}$. In this case, the extremal distribution takes an even simpler form. Since $\xi^3$ is convex on $[0,1]$, Jensen's inequality (see \cite{jensen1906fonctions}) yields:
\begin{equation*}
    \mathbb{E}_{Z}[\xi^3] \geq \left(\mathbb{E}_{Z}[\xi]\right)^3 =\mu^3.
\end{equation*}
This lower bound is attained by the degenerate distribution:
\begin{equation*}
    Z^*_{\min}=\delta_\mu,
\end{equation*}
as illustrated in the right panel of Figure \ref{fig:generalized_moment_example} (dashed line). For this distribution, $\mathbb{E}_{Z^*_{\min}}[\xi]=\mu$ and
$\mathbb{E}_{Z^*_{\min}}[\xi^3]=\mu^3$. Hence, $Z^*_{\min}$ is a minimizing extremal distribution with optimal objective value $\mu^3$.

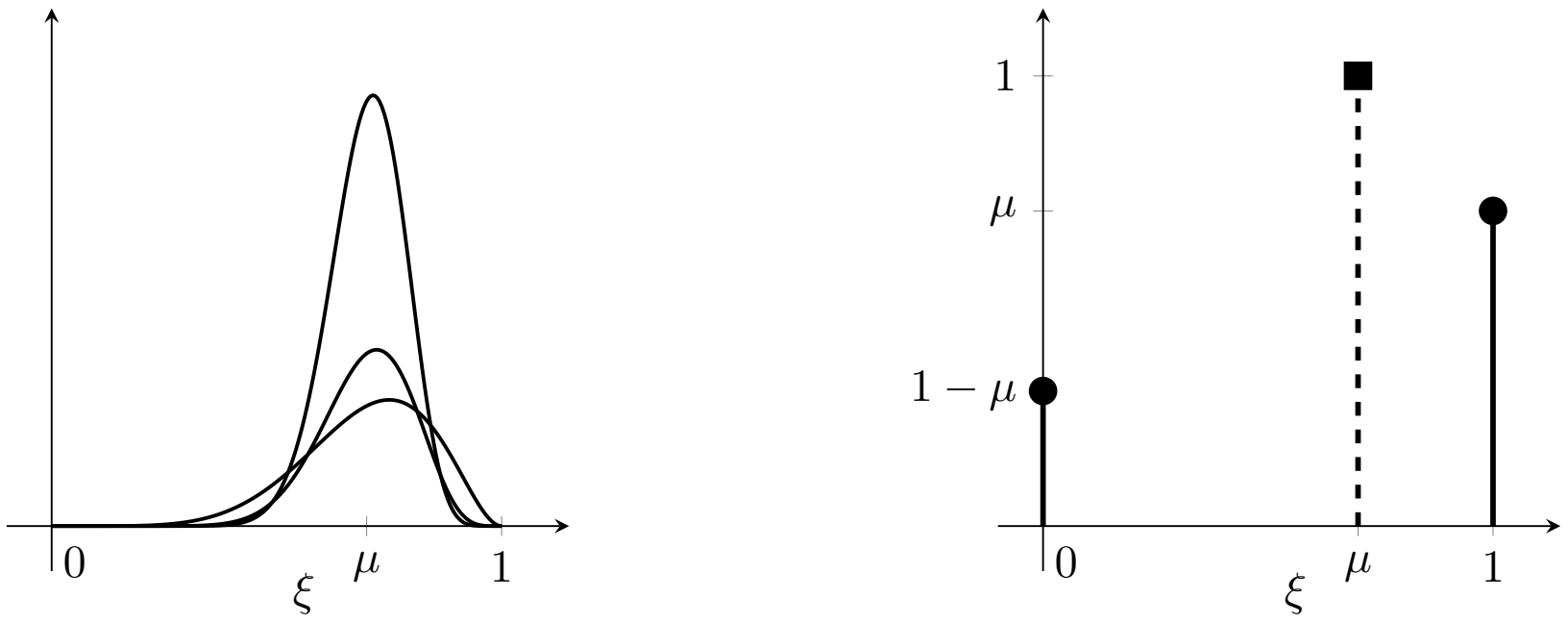
\begin{figure}[t!]
\centering

\begin{tikzpicture}[scale=0.9,transform shape]
\begin{axis}[
    width=0.45\textwidth,
    height=0.45\textwidth,
    xmin=-0.1, xmax=1.15,
    ymin=-0.1, ymax=1.15,
    xlabel={},
    ylabel={},
    xtick={0.7,1},
    xticklabels={$\mu$,$1$},
    ytick=\empty,
    domain=0:1,
    samples=200,
    axis x line=middle,
    axis y line=middle,
    axis equal,
    clip=false
]

\addplot[
    thick
] {0.1*252*x^6*(1-x)^2};

\addplot[
    thick
] {0.1*162792*x^13*(1-x)^5};

\addplot[
    thick
] {0.1*180270090*x^20*(1-x)^8};

\node[anchor=west] at (axis cs:-0.01,-0.08) {$0$};
\node[anchor=west] at (axis cs:0.5,-0.15) {$\xi$};
\end{axis}
\end{tikzpicture}
\hspace*{2cm}
\begin{tikzpicture}[scale=0.9,transform shape]
\begin{axis}[
    width=0.45\textwidth,
    height=0.45\textwidth,
    xmin=-0.1, xmax=1.15,
    ymin=-0.1, ymax=1.15,
    xlabel={},
    ylabel={},
    xtick={0.7,1},
    xticklabels={$\mu$,$1$},
    ytick={0.3,0.7,1},
    yticklabels={$1-\mu$,$\mu$,$1$},
    axis x line=middle,
    axis y line=middle,
    axis equal,
    clip=false
]

\addplot+[
    black,
    very thick,
    ycomb,
    mark=*,
    mark options={black},
    mark size=2.5pt
] coordinates {
    (0,0.3)
    (1,0.7)
};

\addplot+[
    black,
    dashed,
    very thick,
    ycomb,
    mark=square*,
    mark size=2.5pt,
    mark options={
        solid,
        black
    }
] coordinates {
    (0.7,1)
};
\node[anchor=west] at (axis cs:-0.01,-0.08) {$0$};
\node[anchor=west] at (axis cs:0.5,-0.15) {$\xi$};
\end{axis}
\end{tikzpicture}

\caption{Example \ref{example_generalized}: illustrative probability distributions supported on $[0,1]$ with prescribed mean $\mu$ (left panel), and extremal distributions corresponding to the maximization (solid lines) and minimization (dashed line) problems (right panel).}\label{fig:generalized_moment_example}

\end{figure}

This example shows that, although the ambiguity set contains infinitely many probability distributions, both the minimum and maximum expected values are attained by distributions supported on at most two points, consistently with the finite-support property discussed above.
\end{example}

The connection between the generalized moment problem and the derivation of bounds in stochastic programming dates back to the work of \cite{madansky1959bounds}, who exploited moment information to derive upper bounds on the expectation of convex functions. Further developments were provided in \cite{dupavcova1987minimax}, where lower and upper bounds were derived for convex or concave non-differentiable functions by considering one-dimensional ambiguity sets. These contributions laid the foundation for the systematic use of moment information in the construction of bounds in stochastic programming.

In the following, we review the main distributional and functional approximation schemes developed in the literature, highlighting their connection with the generalized moment problem and showing how the two perspectives can be related.

\subsection{Distributional approximation} \label{sec_distributional_approximation}

The aim of distributional approximation techniques is to derive alternative probability distributions $\widetilde{P}$ on $\Xi$ such that the expectation $\mathbb{E}_{\widetilde{P}}\left[\mathcal{Q}(\bm x_0,\bm \xi)\right]$ can be evaluated more easily than $\mathbb{E}_{P}\left[\mathcal{Q}(\bm x_0,\bm \xi)\right]$ and provides a guaranteed lower or upper bound on the latter (see \cite{MaggioniWallace2024}).

Assume that $\Xi$ is compact. The underlying idea is to exploit information about the generalized moments $m_i$ of the original distribution $P$, which are assumed to be known or easily computable. These values define the following ambiguity set $\mathcal{P}_P$, which specializes \eqref{eq:ambiguity_set} to the distributional
approximation setting:
\begin{equation*}
    \mathcal{P}_P :=\left\{Z\in\mathcal{M}_1(\Xi,\mathcal{A})\;\middle|\;\mathbb{E}_{Z}\left[g_i(\bm\xi)\right]=\mathbb{E}_{P}\left[g_i(\bm\xi)\right]=m_i,\ \forall i\in\mathcal{I}\right\}.
\end{equation*}
By construction, $\mathcal{P}_P$ is nonempty, since it contains the original distribution $P$. One may then consider the generalized moment problem \eqref{eq:generalized_moment_problem} in the following two forms:
\begin{equation} \label{eq:distributional_problem_LB}
    \min_{Z \in \mathcal{P}_P} \quad
    \mathbb{E}_{Z}\left[\mathcal{Q}(\bm x_0,\bm \xi)\right]
\end{equation}
and
\begin{equation} \label{eq:distributional_problem_UB}
    \max_{Z \in \mathcal{P}_P} \quad
    \mathbb{E}_{Z}\left[\mathcal{Q}(\bm x_0,\bm \xi)\right],
\end{equation}
whose optimal objective values provide, respectively, a lower and an upper bound on $\mathbb{E}_{P}\left[\mathcal{Q}(\bm x_0,\bm \xi)\right]$.

As discussed in the previous section, under suitable assumptions these problems admit optimal extremal distributions whose supports contain at most $\lvert\mathcal{I}\rvert+1$ points. Therefore, the resulting approximating distributions can be chosen to be discrete with finite support, even when the original distribution $P$ is continuous. This property can substantially simplify the evaluation of the corresponding expectations.

Different distributional approximation bounds proposed in the literature can be characterized by the choice of the generalized moment functions $\{g_i\}_{i\in\mathcal{I}}$ and, consequently, by the distributional information used to define the ambiguity set $\mathcal{P}_P$. These functions can take different forms, including linear and multilinear functions, and are typically chosen to be linearly independent.

In the following, we assume that the recourse function $\mathcal{Q}(\bm x_0,\bm\xi)$ is convex with respect to $\bm\xi$ for any fixed first-stage decision $\bm x_0$. This property holds, for instance, in linear recourse problems with deterministic objective coefficients and recourse matrix, when both $\bm h(\bm\xi)$ and $\bm T(\bm\xi)$ depend affinely on $\bm\xi$.

We first review two classical distributional approximation bounds based on Jensen's and the Edmundson--Madansky inequalities, together with their extensions. We then discuss more general approximation schemes based on barycentric approximations and stochastic dominance.

\paragraph{Jensen's inequality}
For a convex function $f:\Xi\to\mathbb{R}$ defined on a convex set $\Xi$, Jensen's inequality (see \cite{jensen1906fonctions}) states that the expectation of $f(\bm\xi)$ is bounded from below by the value of $f$ evaluated at the expected value of $\bm\xi$, i.e., $f\left(\mathbb{E}_{P}[\bm\xi]\right) \leq \mathbb{E}_{P}\left[f(\bm\xi)\right]$. This inequality can be directly related to the minimization generalized moment problem \eqref{eq:distributional_problem_LB}. Since $\mathcal{Q}(\bm x_0,\bm\xi)$ is convex with respect to $\bm\xi$, Jensen's inequality implies that, for any $Z\in\mathcal{P}_P$:
\begin{equation*}
    \mathcal{Q}\left(\bm x_0,\mathbb{E}_{Z}[\bm\xi]\right) \leq     \mathbb{E}_{Z}\left[\mathcal{Q}(\bm x_0,\bm\xi)\right].
\end{equation*}
If the ambiguity set $\mathcal{P}_P$ preserves the first moment of the original distribution $P$, i.e., $\mathbb{E}_{Z}[\bm\xi]=\mathbb{E}_{P}[\bm\xi]$ for every $Z\in\mathcal{P}_P$, it follows that:
\begin{equation*}
    \mathcal{Q}\left(\bm x_0,\mathbb{E}_{P}[\bm\xi]\right) \leq \mathbb{E}_{Z}\left[\mathcal{Q}(\bm x_0,\bm\xi)\right].
\end{equation*}
Consequently,
\begin{equation*}
    \mathbb{E}_{P}\left[\mathcal{Q}(\bm x_0,\bm\xi)\right]
    \geq
    \min_{Z\in\mathcal{P}_P} \mathbb{E}_{Z}\left[\mathcal{Q}(\bm x_0,\bm\xi)\right]
    \geq
    \mathcal{Q}\left(\bm x_0,\mathbb{E}_{P}[\bm\xi]\right).
\end{equation*}
Moreover, if the degenerate distribution $\delta_{\mathbb{E}_{P}[\bm\xi]}$ belongs to $\mathcal{P}_P$, then Jensen's lower bound $\mathcal{Q}\left(\bm x_0,\mathbb{E}_{P}[\bm\xi]\right)$ coincides with the optimal objective value of \eqref{eq:distributional_problem_LB}. This is the case, for instance, when the ambiguity set $\mathcal{P}_P$ is defined exclusively through the first moment, as in Example \ref{example_generalized}, where the minimizing extremal distribution is concentrated at the prescribed mean. From a computational perspective, Jensen's lower bound is particularly attractive, as it requires evaluating the recourse function at a single point, namely the expected value of $\bm\xi$.

\paragraph{Edmundson--Madansky inequality and its extensions}
While Jensen's inequality provides a lower bound on $\mathbb{E}_{P}\left[\mathcal{Q}(\bm x_0,\bm\xi)\right]$, the Edmundson--Madansky inequality (see \cite{edmundson1957,madansky1959bounds}) provides a corresponding upper bound. In the univariate case, for a convex function $f$ defined over a bounded interval, the inequality is based on the affine function connecting the values of $f$ at the two endpoints of the interval. By convexity, this affine function provides an upper approximation of the original $f$ and, consequently, an upper bound on its expectation. In the multivariate case, when the components of the random vector are independent and their support is a hyperrectangle, the same principle can be extended by considering the vertices of the hyperrectangle.

For the sake of illustration, we first consider the univariate case, i.e., $\Xi=[a,b]$. By convexity of $\mathcal{Q}(\bm x_0,\xi)$, for every $\xi\in[a,b]$ it holds that:
\begin{equation} \label{eq:edmundsonmadanskycoefficients}
    \mathcal{Q}(\bm x_0,\xi) \leq \frac{b-\xi}{b-a}\mathcal{Q}(\bm x_0,a) + \frac{\xi-a}{b-a}\mathcal{Q}(\bm x_0,b).
\end{equation}
Taking the expectation with respect to $P$ yields the Edmundson--Madansky inequality:
\begin{equation*}
    \mathbb{E}_{P}\left[\mathcal{Q}(\bm x_0,\xi)\right] \leq \frac{b-\mathbb{E}_{P}[\xi]}{b-a}\mathcal{Q}(\bm x_0,a) + \frac{\mathbb{E}_{P}[\xi]-a}{b-a}\mathcal{Q}(\bm x_0,b).
\end{equation*}

As in the case of Jensen's inequality, the Edmundson--Madansky inequality can be related to the generalized moment problem by considering an ambiguity set $\mathcal{P}_P$ that is defined exclusively through the first moment of $P$. Let $\mu=\mathbb{E}_{P}[\xi]$ and consider the maximization problem \eqref{eq:distributional_problem_UB}. The Edmundson--Madansky upper bound is attained by the distribution $Z^*_{\max}$ supported on the endpoints $a$ and $b$ of the interval and defined as:
\begin{equation*}
    Z^*_{\max} = \frac{b-\mu}{b-a}\delta_a + \frac{\mu-a}{b-a}\delta_b.
\end{equation*}
This distribution satisfies:
\begin{equation*}
    \mathbb{E}_{Z^*_{\max}}[\xi] =\frac{b-\mu}{b-a}a + \frac{\mu-a}{b-a}b =\mu,
\end{equation*}
and therefore $Z^*_{\max}\in\mathcal{P}_P$. Hence, in this setting, the Edmundson--Madansky inequality can be interpreted as the solution of the maximization generalized moment problem \eqref{eq:distributional_problem_UB} obtained by redistributing the probability mass to the endpoints of the support while preserving the expected value. This is precisely the construction used in Example \ref{example_generalized}, where the support is $[0,1]$ and the extremal distribution places probability masses $1-\mu$ and $\mu$ at $0$ and $1$, respectively.

Further extensions of the Edmundson--Madansky inequality to dependent random variables can be found in \cite{kall1987stochastic,frauendorfer1988solving}. A major limitation of the classical multivariate Edmundson--Madansky bound is that the number of evaluation points grows exponentially with the dimension $K$ of the random vector $\bm\xi$, reaching $2^K$ points. Consequently, the computation of the bound may become prohibitively expensive for high-dimensional random vectors. To overcome this limitation, several alternative bounding schemes have been proposed in the literature to reduce the number of evaluation points required to compute a guaranteed upper bound. In particular, \cite{BirgeWets1986} and \cite{GassmannZiemba1986} proposed an upper bound based on first-order moment information and simplicial support, which requires only $K+1$ evaluation points for a $K$-dimensional random vector. Moreover, this bound allows for general dependence structures. While substantially reducing the number of evaluation points compared with the Edmundson--Madansky bound, this approach generally provides a weaker upper bound (see \cite{kall1987stochastic}).

Another approach aimed at reducing the computational burden of the Edmundson--Madansky bound is the piecewise linear upper bound proposed independently in \cite{BirgeWets1986} and \cite{Wallace1987}. Under suitable assumptions on the recourse problem and the distribution of the random vector, this technique constructs an upper approximation of the recourse function and requires only $K+1$ linear programs for a $K$-dimensional random vector, instead of the $2^K$ evaluations required by the Edmundson--Madansky bound. However, neither bound uniformly dominates the other, as their relative tightness depends on the problem under consideration (see \cite{MaggioniWallace2024}). An illustrative application of these bounds is provided in Example \ref{example_PLbound}, following the discussion of functional approximation techniques.

\paragraph{Barycentric approximation and stochastic dominance}

A further class of distributional approximation schemes relies on barycentric approximation. The underlying idea is to construct alternative probability distributions by redistributing the probability mass of the original distribution while preserving suitable barycentric properties. In particular, probability mass can be concentrated at conditional barycenters or redistributed among suitable extreme points of the support. For convex functions, these two operations yield, respectively, lower and upper bounds on the expected value under the original distribution.

Barycentric approximation schemes were developed in \cite{frauendorfer1996barycentric,FrauendorferSchurle2001} and subsequently extended in \cite{Kuhn2005,FraKuhSch2011}. These constructions are closely related to the concept of \emph{stochastic dominance}, which provides a formal framework for ordering probability distributions according to the expected values they induce for specific classes of functions (see \cite{MullerStoyan2002}). This connection was exploited in \cite{MagPfl2019} to construct guaranteed bounds for stochastic programming problems. In the following, we review this approach in the context of two-stage stochastic programs.

Let $Z$ and $\overline Z$ be two probability distributions on a convex set $\Xi \subseteq \mathbb{R}^K$. The distribution $Z$ is dominated by $\overline Z$ in the \emph{first-order stochastic dominance} sense, denoted by $Z\preceq_{\mathrm{FSD}}\overline Z$, if:
\begin{equation*}
    \mathbb{E}_{Z}[f(\bm\xi)] \leq \mathbb{E}_{\overline Z}[f(\bm\xi)],
\end{equation*}
for every nondecreasing integrable function $f:\Xi\to\mathbb{R}$. Intuitively, this means that $\overline Z$ tends to assign more probability mass to larger realizations than $Z$. Conversely, if $f$ is nonincreasing, the inequality is reversed, i.e.,
$\mathbb{E}_{\overline{Z}}[f(\boldsymbol{\xi})] \leq \mathbb{E}_{Z}[f(\boldsymbol{\xi})]$.

Similarly, $Z$ is dominated by $\overline Z$ in the \emph{convex-order stochastic dominance} sense, denoted by $Z\preceq_{\mathrm{CXD}}\overline Z$, if:
\begin{equation*}
    \mathbb{E}_{Z}[f(\bm\xi)] \leq \mathbb{E}_{\overline Z}[f(\bm\xi)],
\end{equation*}
for every convex integrable function $f:\Xi\to\mathbb{R}$. An important property of the convex order is that two distributions that are comparable in this order necessarily have the same first moment, provided that their first moments exist. Intuitively, distributions that are smaller in the convex order can be obtained by concentrating probability mass around conditional barycenters, as in Jensen's inequality. Conversely, distributions that are larger in the convex order can be constructed by redistributing probability mass toward suitable extreme points while preserving the first moment, as in the Edmundson--Madansky inequality. Hence, the distributions underlying Jensen's and Edmundson--Madansky inequalities can be interpreted as lower and upper approximations of the original distribution in the convex order (see \cite{MagPfl2019}).

These dominance relations can be exploited to construct lower and upper bounds for stochastic programming problems. In the two-stage setting considered here, we focus on the convex order, while first-order stochastic dominance will be discussed in the context of multi-stage stochastic programming problems in Section \ref{sec_multistage_bounds}.

Suppose that the support $\Xi$ is partitioned into a finite collection of disjoint subsets $\{A_j\}_{j\in\mathcal{J}}$. Let $P_j:=P(\cdot\mid A_j)$ denote the conditional distribution on $A_j$ and $p_j:=P(A_j)$ its probability mass. A lower approximating distribution can be obtained by concentrating the probability mass $p_j$ of each subset $A_j$ at its barycenter $\bm z_j:=\mathbb{E}_{P_j}[\bm\xi]$, yielding:
\begin{equation*}
    \underline P=\sum_{j\in\mathcal{J}}p_j\delta_{\bm z_j}.
\end{equation*}
By Lemma 2.2 in \cite{MagPfl2019}, it holds that:
\begin{equation*}
    \underline P\preceq_{\mathrm{CXD}}P.
\end{equation*}

Conversely, an upper approximating distribution $\overline P$ can be constructed by redistributing, within each subset $A_j$, its probability mass among its extreme points according to suitable barycentric weights. In particular, the barycentric weights express each point in $A_j$ as a convex combination of its extreme points. Hence, the probability mass associated with each point is redistributed among the extreme points according to the same weights, so that its barycenter is preserved. Intuitively, this operation moves probability mass from the interior of $A_j$ toward its boundary while preserving its mean. According to Lemma 2.3 in \cite{MagPfl2019}, the resulting distribution $\overline P$ satisfies:
\begin{equation*}
    P\preceq_{\mathrm{CXD}}\overline P.
\end{equation*}
Combining the two constructions yields:
\begin{equation} \label{eq:convex_order_probabilities}
    \underline P\preceq_{\mathrm{CXD}}P \preceq_{\mathrm{CXD}}\overline P.
\end{equation}

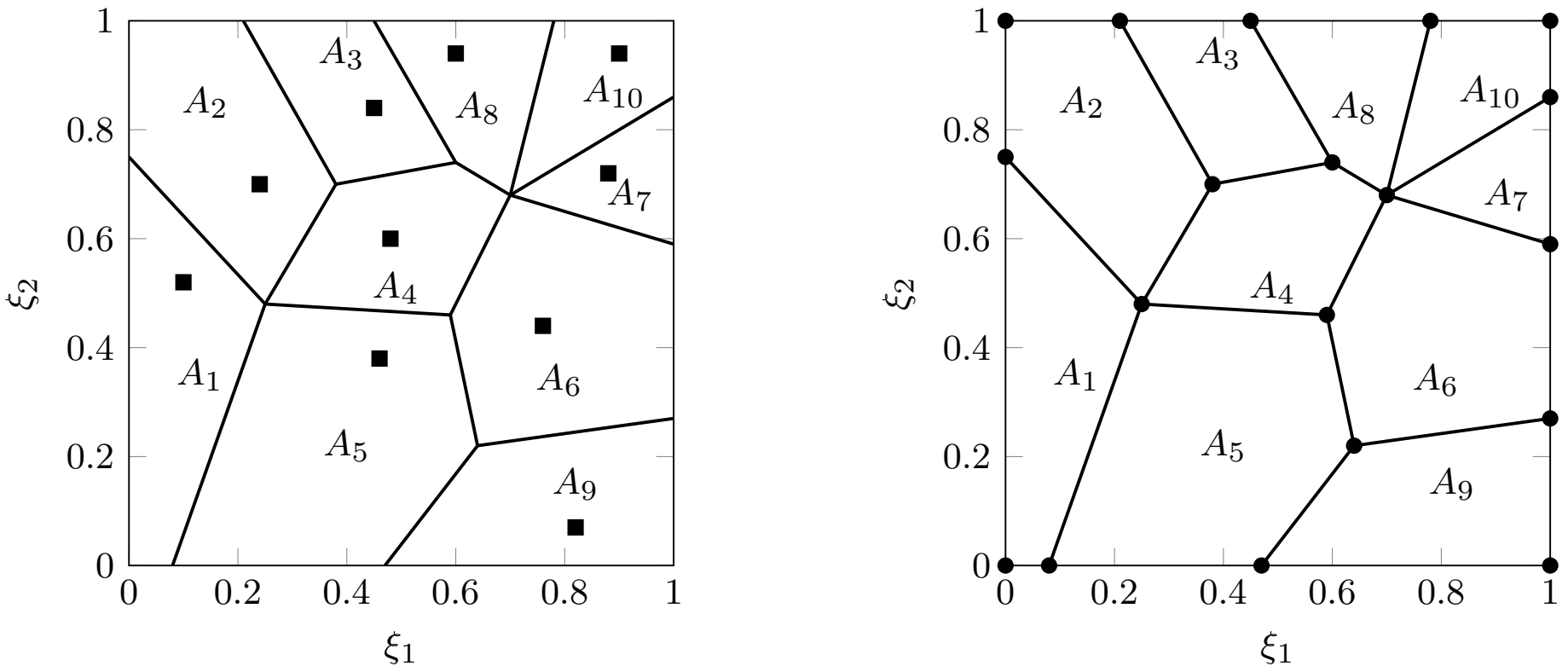
\begin{figure}[t!]
\centering

\begin{minipage}{0.48\textwidth}
\centering

\begin{tikzpicture}[scale=0.9,transform shape]
\begin{axis}[
    width=\textwidth,
    height=\textwidth,
    xmin=0, xmax=1,
    ymin=0, ymax=1,
    axis equal image,
    xlabel={$\xi_1$},
    ylabel={$\xi_2$},
    xtick={0,0.2,0.4,0.6,0.8,1},
    ytick={0,0.2,0.4,0.6,0.8,1},
    tick label style={font=\scriptsize},
    label style={font=\small},
    clip=true
]


\coordinate (v1) at (axis cs:0.25,0.48);
\coordinate (v2) at (axis cs:0.38,0.70);
\coordinate (v3) at (axis cs:0.60,0.74);
\coordinate (v4) at (axis cs:0.70,0.68);
\coordinate (v5) at (axis cs:0.59,0.46);
\coordinate (v6) at (axis cs:0.64,0.22);

\draw[black, thick] (axis cs:0.08,0) -- (v1);
\draw[black, thick] (axis cs:0,0.75) -- (v1);
\draw[black, thick] (axis cs:0.21,1) -- (v2);
\draw[black, thick] (v1) -- (v2);
\draw[black, thick] (v2) -- (v3);
\draw[black, thick] (axis cs:0.45,1) -- (v3);
\draw[black, thick] (v3) -- (v4);
\draw[black, thick](v4) -- (axis cs:0.78,1);
\draw[black, thick] (v4) -- (axis cs:1,0.86);
\draw[black, thick] (v4) -- (axis cs:1,0.59);
\draw[black, thick] (v1) -- (v5);
\draw[black, thick] (v5) -- (v4);
\draw[black, thick] (v5) -- (v6);
\draw[black, thick] (v6) -- (axis cs:1,0.27);
\draw[black, thick] (v6) -- (axis cs:0.47,0);


\addplot[
    only marks,
    mark=square*,
    mark size=1.8pt,
    black
] coordinates {
    (0.10,0.52)
    (0.24,0.70)
    (0.45,0.84)
    (0.48,0.60)
    (0.46,0.38)
    (0.76,0.44)
    (0.88,0.72)
    (0.60,0.94)
    (0.82,0.07)
    (0.90,0.94)
};

\node[black, font=\small] at (axis cs:0.13,0.35) {$A_1$};
\node[black, font=\small] at (axis cs:0.14,0.85) {$A_2$};
\node[black, font=\small] at (axis cs:0.39,0.94) {$A_3$};
\node[black, font=\small] at (axis cs:0.49,0.51) {$A_4$};
\node[black, font=\small] at (axis cs:0.40,0.22) {$A_5$};
\node[black, font=\small] at (axis cs:0.79,0.34) {$A_6$};
\node[black, font=\small] at (axis cs:0.92,0.68) {$A_7$};
\node[black, font=\small] at (axis cs:0.64,0.84) {$A_8$};
\node[black, font=\small] at (axis cs:0.82,0.15) {$A_9$};
\node[black, font=\small] at (axis cs:0.89,0.87) {$A_{10}$};

\end{axis}
\end{tikzpicture}

\end{minipage}
\hfill
\begin{minipage}{0.48\textwidth}
\centering

\begin{tikzpicture}[scale=0.9,transform shape]
\begin{axis}[
    width=\textwidth,
    height=\textwidth,
    xmin=0, xmax=1,
    ymin=0, ymax=1,
    axis equal image,
    xlabel={$\xi_1$},
    ylabel={$\xi_2$},
    xtick={0,0.2,0.4,0.6,0.8,1},
    ytick={0,0.2,0.4,0.6,0.8,1},
    tick label style={font=\scriptsize},
    label style={font=\small},
    clip=true
]


\coordinate (v1) at (axis cs:0.25,0.48);
\coordinate (v2) at (axis cs:0.38,0.70);
\coordinate (v3) at (axis cs:0.60,0.74);
\coordinate (v4) at (axis cs:0.70,0.68);
\coordinate (v5) at (axis cs:0.59,0.46);
\coordinate (v6) at (axis cs:0.64,0.22);

\draw[black, thick] (axis cs:0.08,0) -- (v1);
\draw[black, thick] (axis cs:0,0.75) -- (v1);
\draw[black, thick] (axis cs:0.21,1) -- (v2);
\draw[black, thick] (v1) -- (v2);
\draw[black, thick] (v2) -- (v3);
\draw[black, thick] (axis cs:0.45,1) -- (v3);
\draw[black, thick] (v3) -- (v4);
\draw[black, thick](v4) -- (axis cs:0.78,1);
\draw[black, thick] (v4) -- (axis cs:1,0.86);
\draw[black, thick] (v4) -- (axis cs:1,0.59);
\draw[black, thick] (v1) -- (v5);
\draw[black, thick] (v5) -- (v4);
\draw[black, thick] (v5) -- (v6);
\draw[black, thick] (v6) -- (axis cs:1,0.27);
\draw[black, thick] (v6) -- (axis cs:0.47,0);


\addplot[
    only marks,
    mark=*,
    mark size=1.8pt,
    black
] coordinates {
    (0.08,0)
    (0,0.75)
    (0.25,0.48)
    (0.21,1)
    (0.38,0.70)
    (0.45,1)
    (0.60,0.74)
    (0.70,0.68)
    (0.78,1)
    (1,0.86)
    (1,0.59)
    (0.59,0.46)
    (0.64,0.22)
    (1,0.27)
    (0.47,0)
    (0,0)
    (0,1)
    (1,0)
    (1,1)
};

\node[black, font=\small] at (axis cs:0.13,0.35) {$A_1$};
\node[black, font=\small] at (axis cs:0.14,0.85) {$A_2$};
\node[black, font=\small] at (axis cs:0.39,0.94) {$A_3$};
\node[black, font=\small] at (axis cs:0.49,0.51) {$A_4$};
\node[black, font=\small] at (axis cs:0.40,0.22) {$A_5$};
\node[black, font=\small] at (axis cs:0.79,0.34) {$A_6$};
\node[black, font=\small] at (axis cs:0.92,0.68) {$A_7$};
\node[black, font=\small] at (axis cs:0.64,0.84) {$A_8$};
\node[black, font=\small] at (axis cs:0.82,0.15) {$A_9$};
\node[black, font=\small] at (axis cs:0.89,0.87) {$A_{10}$};

\end{axis}
\end{tikzpicture}

\end{minipage}

\caption{Convex-order stochastic dominance approximations of a distribution $P$ over a partition of the support $\Xi=[0,1]\times [0,1]$: lower approximation (left panel) and upper approximation (right panel).} \label{fig:barycentric_bounds}
\end{figure}

Figure~\ref{fig:barycentric_bounds} illustrates the two constructions for a two-dimensional support.

We now return to the two-stage stochastic programming problem \eqref{eq:two_stage_problem}. Since uncertainty enters the objective through the expected recourse function $\mathbb{E}_{P}[\mathcal{Q}(\bm x,\bm\xi)]$, the convex-order relation \eqref{eq:convex_order_probabilities} can be directly used to bound the optimal objective value. In particular, if the recourse function $\mathcal{Q}(\bm x,\bm\xi)$ is convex in $\bm\xi$ for every feasible $\bm x$, relation \eqref{eq:convex_order_probabilities} implies, for every feasible $\bm x$:
\begin{equation*}
    \mathbb{E}_{\underline P} [\mathcal{Q}(\bm x,\bm\xi)] \leq \mathbb{E}_{P} [\mathcal{Q}(\bm x,\bm\xi)] \leq \mathbb{E}_{\overline P}    [\mathcal{Q}(\bm x,\bm\xi)].
\end{equation*}
Consequently, it holds that:
\begin{equation*}
    \min_{\bm x\in\mathcal{X}}\left\{\bm c^\top\bm x+\mathbb{E}_{\underline P}[\mathcal{Q}(\bm x,\bm\xi)]\right\} \leq v^* \leq \min_{\bm x\in\mathcal{X}}\left\{\bm c^\top\bm x+\mathbb{E}_{\overline P}[\mathcal{Q}(\bm x,\bm\xi)] \right\}.
\end{equation*}
Thus, replacing the original distribution $P$ with the discrete distributions $\underline P$ and $\overline P$ yields, respectively, a lower and an upper bound on the optimal objective value of the original two-stage stochastic program.

The connection between stochastic dominance and the generalized moment problem discussed in the previous section is particularly relevant. Both approaches construct alternative probability distributions to derive bounds on the expectation under the original distribution. However, while the generalized moment problem identifies an extremal distribution for a given function subject to prescribed moment conditions, stochastic dominance establishes an ordering between distributions that holds simultaneously for an entire class of functions. Consequently, stochastic dominance-based bounds do not depend on a specific recourse function.

In the one-dimensional case, when the support $\Xi$ consists of a single interval and no partition is considered, the lower and upper barycentric approximations recover the probability distributions underlying Jensen's and Edmundson--Madansky inequalities, respectively. The following example illustrates how these approximations can be constructed when the support is partitioned into multiple subsets.

\begin{example}\label{example_stochdom1d}
Consider a random variable $\xi$ uniformly distributed over the interval $\Xi=[0,1]$, i.e., $P = \mathcal{U}(0,1)$, and consider the partition of its support given by:
\begin{equation*}
    A_1=[0,0.25) \qquad A_2=[0.25,1].
\end{equation*}
The probability masses associated with the two subsets are:
\begin{equation*}
    p_1=P(A_1)=0.25 \qquad p_2=P(A_2)=0.75.
\end{equation*}
Moreover, the conditional distributions on the two subsets remain uniform and are given by:
\begin{equation*}
    P_1=\mathcal{U}(0,0.25) \qquad P_2=\mathcal{U}(0.25,1),
\end{equation*}
with barycenters:
\begin{equation*}
    z_1=\mathbb{E}_{P_1}[\xi]=0.125 \qquad z_2=\mathbb{E}_{P_2}[\xi]=0.625.
\end{equation*}

The lower approximation $\underline P$ is obtained by concentrating the probability mass of each subset at its barycenter, yielding:
\begin{equation*}
\underline P    = 0.25\,\delta_{0.125} + 0.75\,\delta_{0.625}.
\end{equation*}

Conversely, the upper approximation $\overline P$ is obtained by redistributing the probability mass of each subset among its extreme points while preserving its barycenter. Since the conditional distributions are uniform, the mass of each subset is equally distributed between its two endpoints. Hence:
\begin{equation*}
    \overline P = 0.125\,\delta_0 + 0.5\,\delta_{0.25}+ 0.375\,\delta_1.
\end{equation*}
Notice that $0.25$ is an extreme point of both subsets, and therefore its probability mass is obtained by summing the contributions from $A_1$ and $A_2$, namely $0.125+0.375=0.5$. Figure~\ref{fig_barycentric_example} illustrates the resulting approximations.

\begin{figure}
\centering

\begin{minipage}{0.48\textwidth}
\centering
\begin{tikzpicture}[scale=0.9,transform shape]
\begin{axis}[
    width=\textwidth,
    height=\textwidth,
    xmin=0, xmax=1.1,
    ymin=0, ymax=1.1,
    xlabel={},
    ylabel={},
    xtick={0,0.25,0.625,1},
    xticklabels={$0$,$0.25$,$0.625$,$1$},
    ytick={0.25,0.75,1},
    yticklabels={$0.25$,$0.75$,$1$},
    axis x line=bottom,
    axis y line=left,
    clip=false
]

\addplot+[
    black,
    dashed,
    very thick,
    ycomb,
    mark=square*,
    mark size=2.5pt,
    mark options={black, solid}
] coordinates {
    (0.125,0.25)
    (0.625,0.75)
};

\node at (axis cs:0.5,-0.17) {$\xi$};

\end{axis}
\end{tikzpicture}

\end{minipage}
\hfill
\begin{minipage}{0.48\textwidth}
\centering
\begin{tikzpicture}[scale=0.9,transform shape]
\begin{axis}[
    width=\textwidth,
    height=\textwidth,
    xmin=0, xmax=1.1,
    ymin=0, ymax=1.1,
    xlabel={},
    ylabel={},
    xtick={0,0.25,1},
    xticklabels={$0$,$0.25$,$1$},
    ytick={0.125,0.375,0.5,1},
    yticklabels={$0.125$,$0.375$,$0.5$,$1$},
    axis x line=bottom,
    axis y line=left,
    clip=false
]

\addplot+[
    black,
    very thick,
    ycomb,
    mark=*,
    mark options={black},
    mark size=2.5pt
] coordinates {
    (0,0.125)
    (0.25,0.5)
    (1,0.375)
};

\node at (axis cs:0.5,-0.17) {$\xi$};

\end{axis}
\end{tikzpicture}

\end{minipage}

\caption{Example \ref{example_stochdom1d}: lower (left panel) and upper (right panel) approximations of $P=\mathcal{U}(0,1)$ for the partition $A_1=[0,0.25]$ and $A_2=[0.25,1]$.}
\label{fig_barycentric_example}
\end{figure}
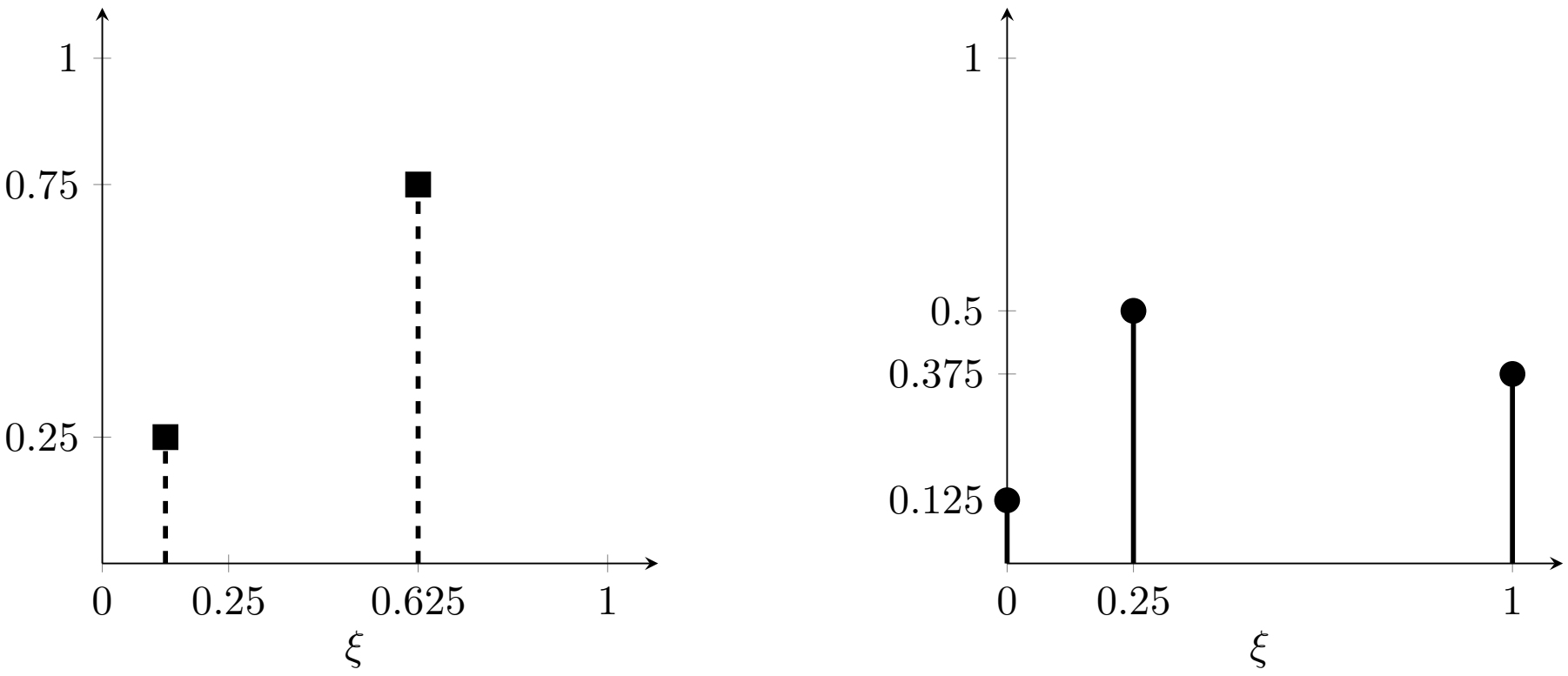

\end{example}

\subsection{Functional approximation} \label{sec_functional_approximation}

In functional approximation approaches, rather than replacing the original probability distribution $P$ with an alternative distribution under which the expectation can be evaluated more easily, the aim is to approximate the recourse function $\mathcal{Q}(\bm x_0,\bm\xi)$ from below and above by two functions $L(\bm\xi)$ and $U(\bm\xi)$, respectively.

Within the framework of the generalized moment problem, these approximating functions are constructed as affine combinations of the generalized moment functions $g_i(\bm\xi)$, $i\in\mathcal{I}$, i.e.:
\begin{equation*}
    L(\bm\xi) := \alpha_0^{L} + \sum_{i\in\mathcal{I}} \alpha_i^{L}g_i(\bm\xi),
    \qquad
    U(\bm\xi) := \alpha_0^{U} + \sum_{i\in\mathcal{I}} \alpha_i^{U}g_i(\bm\xi),
\end{equation*}
where $\alpha_0^L$, $\{\alpha_i^L\}_{i\in\mathcal{I}}$ and $\alpha_0^U$, $\{\alpha_i^U\}_{i\in\mathcal{I}}$ are the corresponding coefficients. Hence, each approximating function is characterized by $|\mathcal{I}|+1$ coefficients.

Recall that the expectations of the generalized moment functions under the original distribution $P$ are known and satisfy $\mathbb{E}_P[g_i(\bm\xi)]=m_i$ for all $i\in\mathcal{I}$, as in \eqref{eq:constr_generalized_moment_problem}. Consequently, the expectations of the approximating functions can be directly evaluated as:
\begin{equation*}
    \mathbb{E}_P[L(\bm\xi)] = \alpha_0^{L} + \sum_{i\in\mathcal{I}}\alpha_i^{L}m_i,
    \qquad \mathbb{E}_P[U(\bm\xi)] = \alpha_0^{U} +
    \sum_{i\in\mathcal{I}}\alpha_i^{U}m_i.
\end{equation*}

To obtain a lower bound on the expected recourse cost, the coefficients defining $L(\bm\xi)$ must be chosen so that:
\begin{equation*}
    L(\bm\xi) \leq \mathcal{Q}(\bm x_0,\bm\xi) \qquad \forall \bm\xi\in\Xi.
\end{equation*}
The tightest lower bound within this class of approximating functions is obtained by maximizing the expectation of $L(\bm\xi)$. Let $\bm\alpha^L:=\left(\alpha_0^L,\{\alpha_i^L\}_{i\in\mathcal{I}}\right)$ denote the vector of coefficients defining $L(\bm\xi)$. Such coefficients can then be determined by solving the following optimization problem:
\begin{equation}
\label{eq:functional_LB}
\begin{aligned}
    \max_{\bm\alpha^L} \quad  & \alpha_0^L + \sum_{i\in\mathcal{I}}\alpha_i^L m_i \\
    \text{s.t.}\quad & \alpha_0^L + \sum_{i\in\mathcal{I}}\alpha_i^L g_i(\bm\xi) \leq \mathcal{Q}(\bm x_0,\bm\xi) \qquad \forall \bm\xi\in\Xi.
\end{aligned}
\end{equation}

Similarly, the tightest upper bound is obtained by requiring $U(\bm\xi)$ to dominate the recourse function over the entire support, i.e.:
\begin{equation*}
    U(\bm\xi) \geq \mathcal{Q}(\bm x_0,\bm\xi) \qquad \forall \bm\xi\in\Xi,
\end{equation*}
and minimizing its expectation. Let $\bm\alpha^U:=\left(\alpha_0^U,\{\alpha_i^U\}_{i\in\mathcal{I}}\right)$ denote the vector of coefficients defining $U(\bm\xi)$. These coefficients can then be determined by solving the following optimization problem:
\begin{equation}
\label{eq:functional_UB}
\begin{aligned}
    \min_{\bm\alpha^U} \quad & \alpha_0^U + \sum_{i\in\mathcal{I}}\alpha_i^U m_i \\
    \text{s.t.}\quad    & \alpha_0^U + \sum_{i\in\mathcal{I}}\alpha_i^U g_i(\bm\xi) \geq \mathcal{Q}(\bm x_0,\bm\xi) \qquad \forall \bm\xi\in\Xi.
\end{aligned}
\end{equation}

By construction, any pair of feasible approximating functions $L(\bm\xi)$ and $U(\bm\xi)$ satisfies:
\begin{equation*}
    \mathbb{E}_P[L(\bm\xi)] \leq \mathbb{E}_P[\mathcal{Q}(\bm x_0,\bm\xi)] \leq \mathbb{E}_P[U(\bm\xi)],
\end{equation*}
and therefore provides lower and upper bounds, respectively, on the expected recourse value.

In the following, we first review functional approximation schemes proposed in the literature, with particular emphasis on the piecewise linear upper bound. We then discuss the connection between distributional and functional approximation through the duality theory of generalized moment problems.

\paragraph{Functional approximation schemes}

The effectiveness of functional approximation depends on both the properties of the recourse function and the computational effort required to construct them and evaluate their expectations. Several approaches exploit structural properties of the recourse function, such as convexity, to construct suitable bounding functions. However, obtaining a function that bounds the recourse function is not sufficient: its expectation must also be computationally tractable. For this reason, particular attention has been devoted to approximating functions with simple analytical expressions, including linear, piecewise linear, and quadratic functions. An important property in this context is separability, which allows a function of a high-dimensional random vector to be expressed as a sum of functions involving only individual components or smaller subsets of the random vector. In particular, when an approximating function is separable with respect to the components of $\bm\xi$, its expectation can be evaluated through univariate integration with respect to the corresponding marginal distributions, substantially reducing the computational effort (see \cite{NarMagWal2023}).

Several functional approximation schemes have been developed, particularly for deriving upper bounds on the expected recourse value. Among these, the \textit{Piecewise Linear upper bound} (PL-bound), developed in \cite{Wallace1987,Birge1988bounds,birge1989sublinear}, exploits the structure of two-stage stochastic linear programs to construct separable upper approximations of the recourse function. Another class of approaches relies on quadratic approximating functions, which exploit second-order moment information of the random parameters (see, e.g., \cite{dula1992upper,dula1992tchebysheff}). A related approach was proposed in \cite{morton1999restricted}, where functional upper bounds are derived by restricting the recourse decisions in an equivalent penalty-based formulation of the original stochastic program.

To illustrate how functional approximation can be exploited to derive computationally tractable bounds for two-stage stochastic linear programs, we next consider an example of the construction of the PL-bound.

\begin{example}\label{example_PLbound}

Consider the following recourse function:
\begin{equation*}
    \mathcal{Q}(\bm x_0,\bm\xi)=\min_{\bm y}\left\{y_1+3y_2:y_1+y_2=0.5+\xi_1+\xi_2,\;0\le y_1\le1,\;0\le y_2\le2\right\},
\end{equation*}
where $\bm\xi=(\xi_1,\xi_2)^\top$ has support $\Xi=[0,1]\times[0,1]$. Let $\overline{\bm y}=(1,2)^\top$ denote the vector of upper bounds on the recourse variables.

In this setting, the PL-bound aims to construct an upper bounding function of the following affine form:
\begin{equation*}
    U(\bm\xi) = U(\xi_1,\xi_2) = \mathcal{Q}(\bm x_0,\bm 0)+d_1\xi_1+d_2\xi_2.
\end{equation*}

The construction begins by solving the recourse problem at $\bm\xi=\bm 0$, whose optimal solution is $\bm y^0=(0.5,0)^\top$, yielding $\mathcal{Q}(\bm x_0,\bm 0)=0.5$. Following the procedure described in \cite{Birge1988bounds}, the initial lower and upper bounds on the auxiliary decision variables are defined as:
\begin{equation*}
    \bm\alpha^1:=-\bm y^0=(-0.5,0)^\top, \qquad \bm\beta^1:=\overline{\bm y}-\bm y^0=(0.5,2)^\top.
\end{equation*}

The coefficients $d_1$ and $d_2$ of the upper bounding function are then determined by solving a sequence of linear optimization problems, one for each component of the random vector. The underlying idea is to construct a feasible recourse decision by combining the initial solution $\bm y^0$ with adjustments associated with the individual random components. At each iteration, the bounds on the auxiliary decision variables are updated to account for the adjustments introduced in the preceding iterations. Further details on this procedure can be found in \cite{MaggioniWallace2024}.

For the first random component, the auxiliary problem is:
\begin{equation*}
\begin{aligned}
    \min_{\bm y}\quad & y_1+3y_2\\
    \text{s.t.}\quad & y_1+y_2=1,\\
    & -0.5\le y_1\le0.5,\quad 0\le y_2\le2.
\end{aligned}
\end{equation*}
The optimal solution is $\bm y^1=(0.5,0.5)^\top$, with optimal objective value $2$, yielding $d_1=2$. Since both components of $\bm y^1$ are nonnegative, the lower bounds remain unchanged, while the upper bounds are reduced by the corresponding adjustments. Hence,
\begin{equation*}
    \bm\alpha^2=(-0.5,0)^\top, \qquad \bm\beta^2=(0,1.5)^\top.
\end{equation*}

For the second random component, the corresponding auxiliary problem becomes:
\begin{equation*}
\begin{aligned}
    \min_{\bm y}\quad & y_1+3y_2\\
    \text{s.t.}\quad & y_1+y_2=1,\\
    & -0.5\le y_1\le0,\quad 0\le y_2\le1.5.
\end{aligned}
\end{equation*}
The optimal solution is $\bm y^2=(0,1)^\top$, with objective value $3$, yielding $d_2=3$.

The resulting PL-bound is therefore given by:
\begin{equation*}
    U(\bm\xi)=0.5+2\xi_1+3\xi_2.
\end{equation*}
Taking expectations, we obtain the following upper bound on the expected recourse value:
\begin{equation*}
    \mathbb E_P[\mathcal{Q}(\bm x_0,\bm\xi)] \leq \mathbb E_P[U(\bm\xi)] = 0.5+2\mathbb E_P[\xi_1]+3\mathbb E_P[\xi_2].
\end{equation*}
Hence, the upper bound can be evaluated using only the first moments of the two random components, without requiring the evaluation of the recourse function over the entire support.

To illustrate the quality of this approximation, observe that the original recourse function can be expressed in the following piecewise linear form:
\begin{equation*}
    \mathcal{Q}(\bm x_0,\bm\xi)=
    \begin{cases}
        0.5+\xi_1+\xi_2, & \xi_1+\xi_2\le0.5,\\
        3(\xi_1+\xi_2)-0.5, & \xi_1+\xi_2>0.5.
    \end{cases}
\end{equation*}
Figure~\ref{fig:PL_bound_3D} compares the original recourse function with its upper functional approximation. While $U(\bm\xi)$ dominates $\mathcal{Q}(\bm x_0,\bm\xi)$ over the entire support $\Xi$, the two functions coincide only for specific realizations of the random vector. The difference between the two functions reflects the induced loss of optimality.

\begin{figure}[htbp]
\centering

\begin{tikzpicture}[scale=0.9,transform shape]
\begin{axis}[
    width=0.85\textwidth,
    height=0.65\textwidth,
    view={60}{8},
    xlabel={$\xi_1$},
    ylabel={$\xi_2$},
    xmin=0, xmax=1,
    ymin=0, ymax=1,
    zmin=0, zmax=6,
    xtick={0,0.5,1},
    ytick={0,0.5,1},
    ztick={0,1,2,3,4,5,6},
    domain=0:1,
    y domain=0:1,
    samples=16,
    samples y=16,
    grid=major,
    grid style={gray!15},
    tick label style={font=\small},
    label style={font=\normalsize},
    legend style={
        draw=none,
        fill=none,
        font=\small,
        at={(0.8,0.35)},
        anchor=north,
        legend columns=2
    }
]

\addplot3[
    surf,
    shader=flat,
    fill=gray!35,
    draw=black!65,
    line width=0.15pt,
    opacity=0.9
]
{max(0.5+x+y,3*(x+y)-0.5)};
\addlegendentry{$\mathcal{Q}(\bm x_0,\bm\xi)$}

\addplot3[
    surf,
    shader=flat,
    fill=gray!80,
    draw=black,
    dashed,
    line width=0.35pt,
    opacity=0.25
]
{0.5+2*x+3*y};
\addlegendentry{$U(\bm\xi)$}

\end{axis}
\end{tikzpicture}

\caption{Example \ref{example_PLbound}: recourse function $\mathcal{Q}(\bm x_0,\bm\xi)$ and its upper functional approximation $U(\bm\xi)$ obtained through the PL-bound over $\Xi=[0,1]\times[0,1]$.}

\label{fig:PL_bound_3D}

\end{figure}
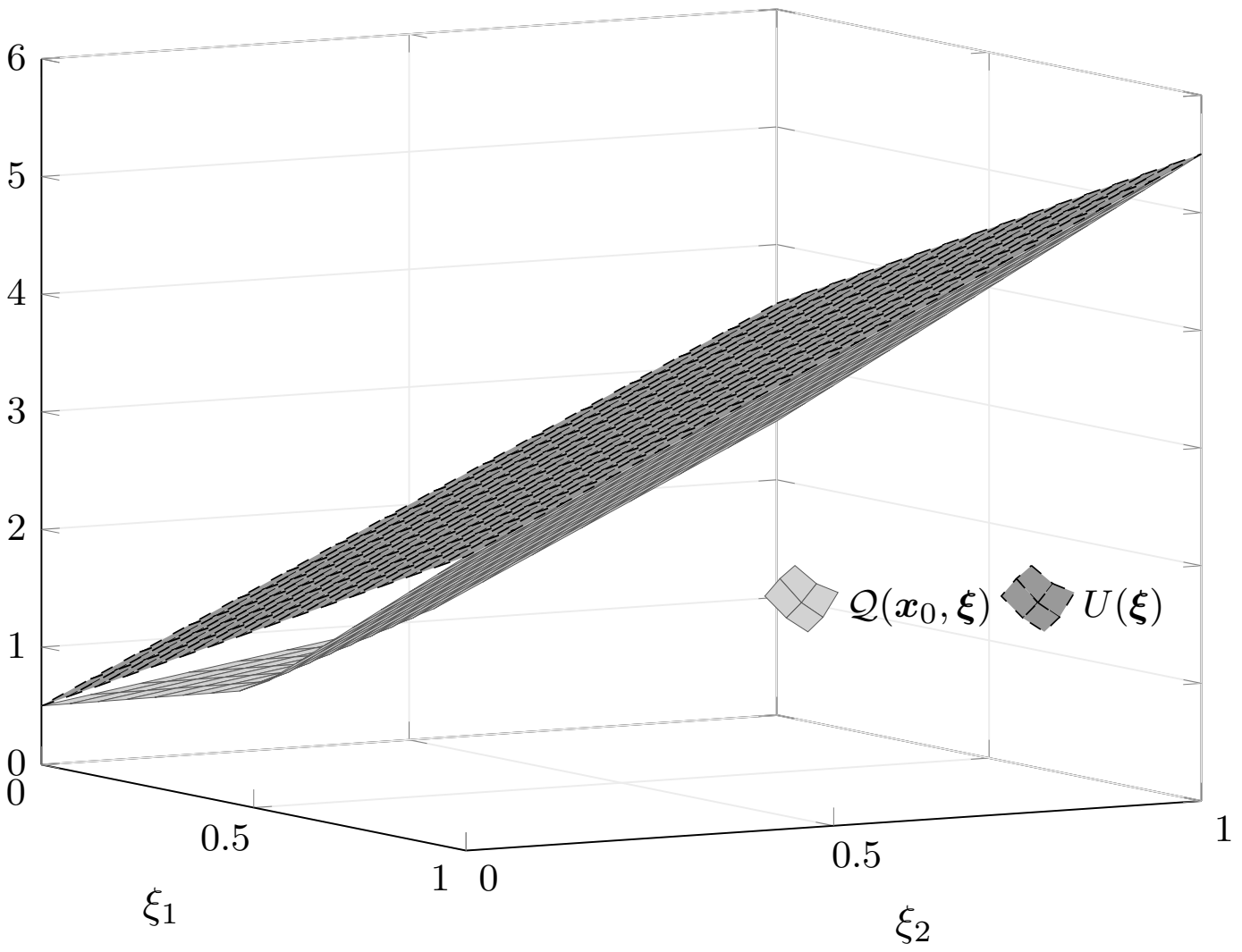
\end{example}

\paragraph{Connection between distributional and functional approximation}

Distributional and functional approximation are closely related through strong duality. In particular, distributional problems \eqref{eq:distributional_problem_LB} and \eqref{eq:distributional_problem_UB} can be interpreted as primal generalized moment problems, while the corresponding functional approximation problems \eqref{eq:functional_LB} and \eqref{eq:functional_UB} represent their dual formulations. Under appropriate conditions for strong duality of the generalized moment problem, the optimal objective values of the corresponding primal and dual problems coincide (see \cite{Kleinhaneveld1986}). Therefore, distributional and functional approximation can be regarded as two complementary perspectives for deriving the same bounds: the former searches for an extremal probability distribution satisfying prescribed generalized moment conditions, whereas the latter searches for an optimal bounding function constructed from the corresponding generalized moment functions.

This connection can be further interpreted through complementary slackness. Assume that strong duality holds and that the corresponding primal and dual problems admit optimal solutions. Let $Z^*_{\min}$ and $Z^*_{\max}$ denote optimal distributions for problems \eqref{eq:distributional_problem_LB} and \eqref{eq:distributional_problem_UB}, respectively, and let $L^*$ and $U^*$ denote the corresponding optimal functional approximations. By complementary slackness, it holds that:
\begin{equation*}
    Z^*_{\min}\left( L^*(\bm\xi)=\mathcal{Q}(\bm x_0,\bm\xi) \right)=1
\end{equation*}
and
\begin{equation*}
    Z^*_{\max}\left(U^*(\bm\xi)=\mathcal{Q}(\bm x_0,\bm\xi)\right)=1.
\end{equation*}
Hence, the optimal functional approximations coincide with the recourse function almost surely with respect to the corresponding optimal distributions. In particular, when these distributions have finite support, their support points are contact points between the recourse function and its optimal lower or upper functional approximation.

The following example illustrates this relationship in a simple setting where both the optimal approximating functions and the corresponding extremal distributions can be derived analytically.

\begin{example}\label{example_functional_approximation}
Consider a one-dimensional random variable $\xi$ with support $\Xi=[0,1]$ and known expected value $\mathbb{E}_P[\xi]=\mu$, with $\mu\in(0,1)$. Let $f(\xi)=\xi^2$ be the function whose expected value is to be bounded. Suppose that only the first moment of the original distribution is preserved, i.e., $g_1(\xi)=\xi$ and $m_1=\mu$. Accordingly, the lower and upper functional approximations take the following affine form:
\begin{equation*}
    L(\xi)=\alpha_0^L+\alpha_1^L\xi, \qquad U(\xi)=\alpha_0^U+\alpha_1^U\xi.
\end{equation*}

For the lower bound, the functional approximation problem \eqref{eq:functional_LB} is as follows:
\begin{equation*}
\begin{aligned}
    \max_{\alpha_0^L,\alpha_1^L}\quad & \alpha_0^L+\alpha_1^L\mu\\
    \text{s.t.}\quad & \alpha_0^L+\alpha_1^L\xi\leq\xi^2 \qquad \forall\xi\in[0,1].
\end{aligned}
\end{equation*}
By convexity of $f$, the optimal affine lower approximation is given by the tangent to $f$ at $\xi=\mu$, i.e.:
\begin{equation*}
    L^*(\xi) = f(\mu)+f'(\mu)(\xi-\mu) = 2\mu\xi-\mu^2.
\end{equation*}
The optimal coefficients are therefore $\alpha_0^L=-\mu^2$ and $\alpha_1^L=2\mu$, yielding the following lower bound:
\begin{equation*}
    \mathbb{E}_P[L^*(\xi)]=2\mu\mathbb{E}_P[\xi]-\mu^2=\mu^2.
\end{equation*}

The corresponding distributional approximation problem \eqref{eq:distributional_problem_LB} is:
\begin{equation*}
\begin{aligned}
    \min_Z\quad & \mathbb{E}_Z[\xi^2]\\
    \text{s.t.}\quad & \mathbb{E}_Z[\xi]=\mu,
\end{aligned}
\end{equation*}
whose optimal distribution concentrates all the probability mass at $\xi=\mu$, i.e.:
\begin{equation*}
    Z^*_{\min}=\delta_\mu.
\end{equation*}
Consistently with complementary slackness, the support of $Z^*_{\min}$ consists of the point $\xi=\mu$, at which the optimal lower functional approximation coincides with the original function, i.e., $L^*(\mu)=f(\mu)=\mu^2$.

Similarly, the upper functional approximation problem \eqref{eq:functional_UB} becomes:
\begin{equation*}
\begin{aligned}
    \min_{\alpha_0^U,\alpha_1^U}\quad & \alpha_0^U+\alpha_1^U\mu\\
    \text{s.t.}\quad & \alpha_0^U+\alpha_1^U\xi\geq\xi^2
    \qquad \forall\xi\in[0,1].
\end{aligned}
\end{equation*}
By convexity of $f$, the secant connecting the endpoints of the support provides the optimal affine upper approximation, yielding:
\begin{equation*}
    U^*(\xi)=\xi.
\end{equation*}
The corresponding optimal coefficients are $\alpha_0^U=0$ and $\alpha_1^U=1$, yielding the following upper bound:
\begin{equation*}
    \mathbb{E}_P[U^*(\xi)]=\mathbb{E}_P[\xi]=\mu.
\end{equation*}

The corresponding distributional approximation problem \eqref{eq:distributional_problem_UB} is:
\begin{equation*}
\begin{aligned}
    \max_Z\quad & \mathbb{E}_Z[\xi^2]\\
    \text{s.t.}\quad    & \mathbb{E}_Z[\xi]=\mu,
\end{aligned}
\end{equation*}
whose optimal distribution is:
\begin{equation*}
    Z^*_{\max} = (1-\mu)\delta_0+\mu\delta_1.
\end{equation*}
In particular,
\begin{equation*}
    Z^*_{\max}(\xi=0)=1-\mu, \qquad Z^*_{\max}(\xi=1)=\mu.
\end{equation*}
Again, consistently with complementary slackness, the support points of $Z^*_{\max}$ are contact points between the optimal upper functional approximation and the original function, since $U^*(0)=f(0)=0$ and $U^*(1)=f(1)=1$.

Consequently, the functional and distributional approximation problems yield the same lower and upper bounds:
\begin{equation*}
    \mathbb{E}_P[L^*(\xi)] =\mathbb{E}_{Z^*_{\min}}[f(\xi)]=\mu^2
\end{equation*}
and
\begin{equation*}
    \mathbb{E}_P[U^*(\xi)] =\mathbb{E}_{Z^*_{\max}}[f(\xi)]=\mu,
\end{equation*}
respectively. Hence,
\begin{equation*}
    \mu^2\leq\mathbb{E}_P[f(\xi)]\leq\mu.
\end{equation*}

Figure~\ref{fig:functional_approximation_example} illustrates the optimal lower and upper functional approximations and the corresponding contact points.

\begin{figure}[htbp]
\centering

\begin{tikzpicture}[scale=0.9,transform shape]
\begin{axis}[
    width=0.5\textwidth,
    height=0.5\textwidth,
    xmin=0, xmax=1.10,
    ymin=-0.20, ymax=1.10,
    xlabel={$\xi$},
    axis lines=left,
    domain=0:1,
    samples=200,
    xtick={0,0.4,1},
    xticklabels={$0$,$\mu$,$1$},
    ytick={0,0.16,1},
    yticklabels={$0$,$\mu^2$,$1$},
    tick label style={font=\small},
    label style={font=\normalsize}
]

\addplot[
    black,
    very thick
] {x^2};

\addplot[
    black,
    thick,
    dashed
] {0.8*x-0.16};

\addplot[
    black,
    thick,
    dashdotted
] {x};

\addplot[
    only marks,
    mark=square*,
    mark size=2.5pt,
    black
] coordinates {(0.4,0.16)};

\addplot[
    only marks,
    mark=*,
    mark size=2.5pt,
    black
] coordinates {(0,0) (1,1)};

\addplot[
    gray,
    thin,
    dotted
] coordinates {(0.4,-0.20) (0.4,0.16)};
\addplot[
    gray,
    thin,
    dotted
] coordinates {(0,0.16) (0.4,0.16)};

\node[
    anchor=north,
    font=\small
] at (axis cs:0.8,1.05) {$U^*(\xi)$};

\node[
    anchor=north,
    font=\small
] at (axis cs:0.8,0.43) {$L^*(\xi)$};

\node[
    anchor=north,
    font=\small
] at (axis cs:1,0.88) {$f(\xi)$};

\end{axis}
\end{tikzpicture}

\caption{Example \ref{example_functional_approximation}: optimal lower and upper functional approximations of $f(\xi)=\xi^2$ over $\Xi=[0,1]$. The marked points indicate where the optimal approximating functions $L^*(\xi)$ and $U^*(\xi)$ coincide with the original function $f(\xi)$.} \label{fig:functional_approximation_example}

\end{figure}
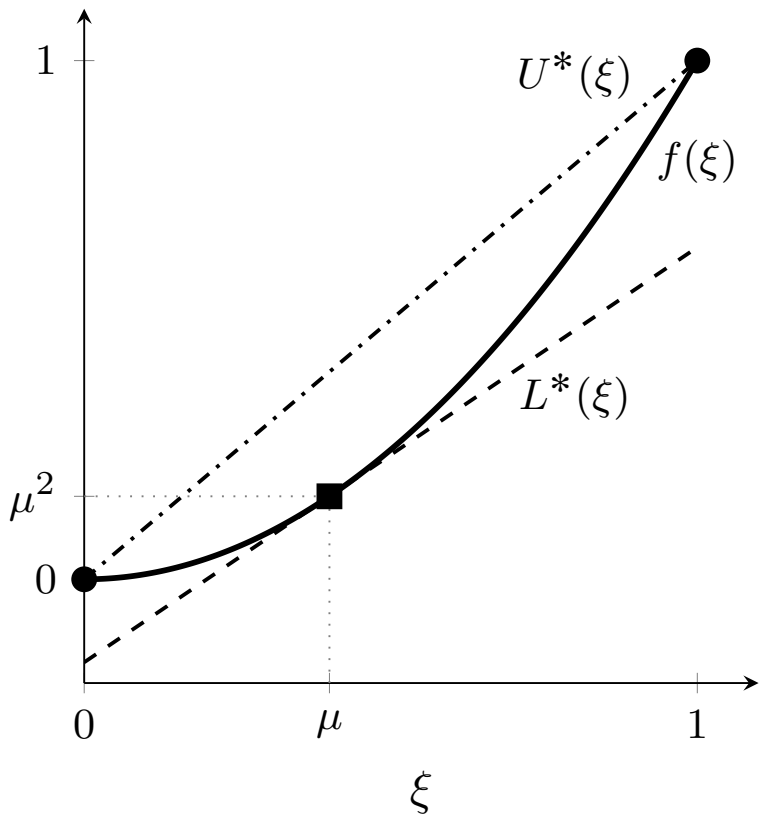

\end{example}

\section{Bounds based on scenario grouping} \label{sec_scenario_grouping}

An alternative class of bounding techniques for stochastic programming problems relies on scenario grouping. These techniques assume that uncertainty is represented by a finite set of scenarios. Unlike distributional and functional approximation techniques, which approximate the underlying probability distribution or the recourse function, respectively, scenario grouping techniques exploit the structure of the stochastic program by considering subproblems defined over different subsets of scenarios. Early contributions in this direction date back to \cite{Birge1982}, who introduced the concept of pair subproblems for two-stage stochastic programs. This idea was subsequently extended by \cite{SandikciKongSchaefer2013}, who derived lower bounds by solving subproblems associated with different groups of scenarios. In \cite{MagPfl2016}, scenario groupings were organized into a hierarchical structure, referred to as a \textit{refinement chain}, to derive progressively tighter lower bounds on the optimal objective value.

We first review lower-bounding techniques based on scenario grouping, starting from the classical wait-and-see bound and subsequently discussing the more general refinement chain framework. We then discuss upper-bounding techniques based on the evaluation of first-stage solutions obtained from reduced stochastic programs.

Throughout this section, we assume that the probability distribution $P$ has finite support $\Xi=\Xi_N:=\{\bm\xi^1,\ldots,\bm\xi^N\}$, where each scenario $\bm\xi^s$ is associated with a probability $p^s:=P(\bm\xi^s)>0$, with $\sum_{s=1}^N p^s=1$. Such a finite scenario representation may also result from a sampling or discretization procedure applied to an originally non-discrete probability distribution. In the latter case, the bounds discussed in this section refer to the resulting discrete stochastic programming problem. Under this assumption, the two-stage stochastic program \eqref{eq:two_stage_problem} can be reformulated as the following deterministic equivalent:
\begin{subequations}\label{eq:DEP}
\begin{align}
\min_{\bm x,\bm y^s} \quad & \bm c^\top\bm x+ \sum_{s=1}^Np^s (\bm q^s)^\top\bm y^s \\
\text{s.t.}\quad &\bm A\bm x=\bm b, \quad \bm x\geq \bm 0\\
&\bm W\bm y^s+\bm T^s\bm x=\bm h^s &&\forall s=1,\ldots,N \\
&\bm y^s\geq\bm 0 &&\forall s=1,\ldots,N,
\end{align}
\end{subequations}
where $\bm q^s=\bm q(\bm\xi^s)$, $\bm T^s=\bm T(\bm\xi^s)$, and $\bm h^s=\bm h(\bm\xi^s)$. While the second-stage decision variables $\bm y^s$ are scenario-dependent, the first-stage decision variables $\bm x$ must be common to all scenarios, consistently with the non-anticipativity constraints (see \cite{BirLou2011}).

The simplest lower bound within this framework is given by the \textit{Wait-and-See} (WS) value (see \cite{madansky1960inequalities}), which is obtained by relaxing the non-anticipativity constraints and allowing first-stage decisions to depend on the scenario realization. This leads to $N$ independent single-scenario subproblems. For each scenario $s=1,\ldots,N$, the corresponding optimization problem is formulated as follows:
\begin{subequations}\label{eq:WS_pb}
\begin{align}
\min_{\bm x,\bm y^s} \quad & \bm c^\top\bm x+(\bm q^s)^\top\bm y^s\\
\text{s.t.}\quad &\bm A\bm x=\bm b, \quad \bm x\geq \bm 0\\
&\bm W\bm y^s+\bm T^s\bm x=\bm h^s \\
&\bm y^s\geq\bm 0.
\end{align}
\end{subequations}

Let $v^*(\bm\xi^s)$ denote the optimal objective value of the single-scenario problem \eqref{eq:WS_pb}. The WS is then obtained as the probability-weighted sum of the optimal objective values of the single-scenario subproblems, i.e.,
\begin{equation*}
v_{\mathrm{WS}}:= \sum_{s=1}^N p^s v^*(\bm\xi^s)\leq v^*.
\end{equation*}
Although computationally attractive, since it requires solving independent single-scenario optimization problems, the WS bound may be rather weak due to the complete relaxation of the non-anticipativity requirement.

A generalization of the wait-and-see approach consists of grouping scenarios into subsets and solving a stochastic program for each subset. In this way, the nonanticipativity requirement is enforced within each group of scenarios but relaxed across different groups. Following \cite{MagPfl2016}, scenario groupings can be organized into a refinement chain consisting of $J$ levels, represented as follows:
\begin{equation*}
\begin{array}{clc}
\text{level }J && \Xi_1^{(J)}=\Xi_N\\
\vdots && \vdots\\
\text{level }j && \big(\Xi_1^{(j)},\Xi_2^{(j)},\ldots,\Xi_{m_j}^{(j)}\big)\\
\vdots && \vdots\\
\text{level }1 && \big(\Xi_1^{(1)},\Xi_2^{(1)},\ldots,\Xi_{m_1}^{(1)}\big).
\end{array}
\end{equation*}
At each level $j=1,\ldots,J$, a collection of $m_j$ subsets of $\Xi_N$ is considered, whose union covers the entire scenario set. Moreover, each subset at level $j\geq 2$ is obtained as the union of subsets from the preceding level. Under this convention, the top level $J$ consists of a single subset containing all scenarios, while decreasing the level index corresponds to progressively finer scenario groupings.

Associated with the refinement chain of scenarios is a corresponding hierarchy of probability distributions. Let $P_i^{(j)}$ denote the probability distribution associated with subset $\Xi_i^{(j)}$, for $j=1,\ldots,J$ and $i=1,\ldots,m_j$. These distributions are required to satisfy the following properties:
\begin{itemize}
\item[(P1)] Each distribution $P_i^{(j)}$ is supported on the corresponding subset $\Xi_i^{(j)}$.

\item[(P2)] At each level $j=1,\ldots,J$, the original distribution $P$ can be expressed as a convex combination of the distributions $\{P_{i}^{(j)}\}_{i=1}^{m_j}$ associated with that level, using non-negative \textit{intra-level weights} $\{\pi_i^{(j)}\}_{i=1}^{m_j}$.

\item[(P3)] For each level $j=2,\ldots,J$, every distribution $P_i^{(j)}$ can be expressed as a convex combination of distributions $\{P_{k}^{(j-1)}\}_{k=1}^{m_{j-1}}$ from the preceding level, using non-negative \textit{inter-level weights} $\{\pi_{k,i}^{(j-1,j)}\}_{k=1}^{m_{j-1}}$.
\end{itemize}

Different constructions of refinement chains are possible, provided that properties (P1)-(P3) are satisfied. Two particularly relevant cases are based on \textit{fixed-scenario groupings}, in which a common subset of scenarios is shared across all groups, and \textit{disjoint scenario groupings}, in which the subsets at each level form a partition of the original scenario set. Further details on these constructions and the computation of the corresponding weights can be found in \cite{MagPfl2016}.

Once a refinement chain has been constructed, a lower bound on $v^*$ can be obtained by solving a stochastic program for each subset of scenarios at a given refinement level. Specifically, for each level $j=1,\ldots,J$ and each subset $\Xi_i^{(j)}$, with $i=1,\ldots,m_j$, the corresponding subproblem is formulated as follows:
\begin{subequations}\label{eq:group_subproblem}
\begin{align}
\min_{\bm x,\bm y^s} \quad & \bm c^\top\bm x+ \sum_{s:\bm\xi^s\in\Xi_i^{(j)}} P_i^{(j)}(\bm\xi^s)(\bm q^s)^\top\bm y^s \\
\text{s.t.}\quad &\bm A\bm x=\bm b, \quad \bm x\geq \bm 0\\
&\bm W\bm y^s+\bm T^s\bm x=\bm h^s &&\forall s:\bm\xi^s\in\Xi_i^{(j)} \\
&\bm y^s\geq\bm 0 &&\forall s:\bm\xi^s\in\Xi_i^{(j)}.
\end{align}
\end{subequations}
Let $v^*(\Xi_i^{(j)})$ denote the optimal objective value of subproblem \eqref{eq:group_subproblem}. By combining the optimal objective values of all subproblems at level $j$ using the corresponding intra-level weights (see property (P2)), the following lower bound is obtained:
\begin{equation*}
    v_j:=\sum_{i=1}^{m_j}\pi_i^{(j)}v^*(\Xi_i^{(j)}).
\end{equation*}
Repeating this procedure across all levels of the refinement chain yields a monotonically nondecreasing sequence of lower bounds satisfying:
\begin{equation}\label{eq:monotonic_chain_LB}
    v_1 \leq v_2 \leq \ldots \leq v_J=v^*.
\end{equation}

If the subsets at the bottom level $1$ consist of individual scenarios, the corresponding lower bound coincides with the WS bound, i.e., $v_1=v_{\mathrm{WS}}$. Hence, the wait-and-see approach can be interpreted as a special case of the refinement chain framework.

The following example illustrates the construction of a refinement chain based on fixed-scenario groupings and the resulting sequence of lower bounds.

\begin{example}\label{example_LB_refchain}
Consider the following two-stage stochastic optimization problem:
\begin{subequations} \label{example_problem_LB_refchain}
\begin{align}
    \min_{x,y_1^s,y_2^s} & \quad -x+\sum_{s=1}^5p^s(-2y^s_1-y_2^s) \\
    \text{s.t.} & \quad y_1^1+2y_2^1-2x=1 \\
    & \quad y_1^2+2y_2^2+x=6 \\
    & \quad y_1^3+2y_2^3-x=2 \\
    & \quad y_1^4+2y_2^4-x=3 \\
    & \quad y_1^5+2y_2^5+2x=1 \label{constraint_infeasible_EEV} \\
    & \quad 0\leq x\leq 10 \\
    & \quad y_1^s,y_2^s\geq 0 && \forall s=1,\ldots,5.
\end{align}
\end{subequations}
The scenario set is given by $\Xi_N=\{\bm\xi^1,\bm\xi^2,\bm\xi^3,\bm\xi^4,\bm\xi^5\}$, with associated probabilities
$p^1=0.6$, $p^2=0.1$, $p^3=0.05$, $p^4=0.15$, and $p^5=0.1$. Consider a refinement chain consisting of three levels, in which scenario $\bm\xi^1$ is fixed across all subsets:
\begin{equation*}
\begin{array}{ccc}
     \text{Level } j & \big\{\Xi_{i}^{(j)}\big\}_{i=1}^{m_j} \\[1.5ex]
     3 & \Xi_1^{(3)}=\Xi_N & \big(\{\bm \xi^{1},\bm \xi^{2},\bm \xi^{3},\bm \xi^{4},\bm \xi^{5}\}\big)\\[1.5ex]
     2 & \big(\Xi_{1}^{(2)},\Xi_{2}^{(2)}\big) & \big(\{\bm \xi^{1},\bm \xi^{2},\bm \xi^{3}\},\{\bm \xi^{1},\bm \xi^{4},\bm \xi^{5}\}\big)\\[1.5ex]
     1 & \big(\Xi_{1}^{(1)},\Xi_{2}^{(1)},\Xi_{3}^{(1)},\Xi_{4}^{(1)}\big) & \big(\{\bm \xi^{1},\bm \xi^{2}\},\{\bm \xi^{1},\bm \xi^{3}\},\{\bm \xi^{1},\bm \xi^{4}\},\{\bm \xi^{1},\bm \xi^{5}\}\big)
\end{array}
\end{equation*}

Since scenario $\bm\xi^1$ belongs to every subset, the associated probability distributions are constructed by preserving its original probability $p^1=0.6$ and redistributing the remaining probability mass proportionally among the other scenarios in each subset. Further details on the computation of the updated scenario probabilities and the corresponding intra-level weights can be found in \cite{MagPfl2016}.

At level $1$, the refinement chain consists of four subsets, each containing two scenarios. Solving the corresponding subproblems yields the following optimal objective values:
\begin{equation*}
\begin{aligned}
v^*(\Xi_1^{(1)})&=-21.6,&
v^*(\Xi_2^{(1)})&=-44.8,\\
v^*(\Xi_3^{(1)})&=-45.6,&
v^*(\Xi_4^{(1)})&=-2.9.
\end{aligned}
\end{equation*}

The associated intra-level weights are given by:
\begin{equation*}
(\pi_1^{(1)},\pi_2^{(1)},\pi_3^{(1)},\pi_4^{(1)}) =(0.25, 0.125, 0.375, 0.25).
\end{equation*}

Therefore, the lower bound at level $1$ is:
\begin{equation*}
v_1=\sum_{i=1}^4 \pi_i^{(1)}v^*(\Xi_i^{(1)})=-28.825.
\end{equation*}

At level $2$, the scenarios are grouped into two subsets. The corresponding optimal subproblem values are:
\begin{equation*}
v^*(\Xi_1^{(2)})\approx-23.733, \qquad v^*(\Xi_2^{(2)})=-4.58,
\end{equation*}
with associated intra-level weights:
\begin{equation*}
(\pi_1^{(2)},\pi_2^{(2)}) = (0.375,0.625).
\end{equation*}

The resulting lower bound at level 2 is:
\begin{equation*}
v_2=\sum_{i=1}^2 \pi_i^{(2)}v^*(\Xi_i^{(2)})\approx -11.763.
\end{equation*}

Finally, level $3$ consists of a single subset containing all five scenarios. The corresponding subproblem coincides with the original stochastic program, and therefore:
\begin{equation*}
v_3=v^*=-5.3.
\end{equation*}

For comparison, the WS bound is given by $v_{\mathrm{WS}}=-39.7$.

Hence, the considered refinement chain yields the following monotonically nondecreasing sequence of lower bounds:
\begin{equation*}
-39.7 \leq -28.825 \leq -11.763 \leq -5.3.
\end{equation*}
\end{example}

From a computational perspective, the refinement chain framework involves a trade-off between the computational effort required to solve the subproblems and the tightness of the resulting bounds. At lower refinement levels (i.e., for smaller values of $j$), a larger number of smaller subproblems is generally considered. These subproblems are typically easier to solve and can be solved independently, potentially exploiting parallel computing. As the refinement level increases, the number of subproblems generally decreases, while their size and computational complexity increase. At the same time, as established by \eqref{eq:monotonic_chain_LB}, the resulting lower bounds become progressively tighter, eventually recovering the optimal objective value $v^*$ of the deterministic equivalent problem \eqref{eq:DEP}. Therefore, the choice of the refinement level involves balancing the desired tightness of the bound against the computational effort required to obtain it.

A further challenge within the refinement chain framework concerns the construction of scenario groups that yield tight lower bounds while maintaining computationally tractable subproblems. In this direction, \cite{ryan2020optimization} proposed a scenario grouping method for two-stage stochastic programs based on the selection of scenario partitions that maximize an estimate of the improvement in the lower bound. More recently, \cite{MagCavFac2026} developed an optimization-based framework for constructing refinement chains through a mixed-integer programming formulation that optimizes scenario groupings across multiple refinement levels while preserving the hierarchical structure of the chain and the monotonicity of the resulting lower bounds.

\paragraph{Upper bounds for two-stage stochastic programs} \label{sec_upperbounds}

While the lower bounds discussed above are obtained by relaxing the non-anticipativity requirement across scenario groups, upper bounds can be derived by exploiting the first-stage solutions obtained from reduced stochastic programming problems. More specifically, any first-stage solution that is feasible for the original stochastic program provides an upper bound on its optimal objective value when evaluated with respect to the original probability distribution $P$. The underlying idea is therefore to construct promising first-stage solutions by solving smaller and computationally more tractable optimization problems.

A classical approach consists of replacing the random vector $\bm\xi$ with its expected value $\bar{\bm\xi}=\mathbb{E}_P[\bm\xi]$, leading to the \textit{Expected Value} problem (EV, see \cite{BirLou2011}). Let $\bar{\bm x}$ denote the optimal first-stage solution of the EV problem. The \textit{Expectation of Expected Value} (EEV) is obtained by fixing $\bar{\bm x}$ in the original stochastic program \eqref{eq:DEP} and evaluating its expected objective value, i.e.:
\begin{subequations}
\begin{align*}
\min_{\bm y^s} \quad & \bm c^\top\bar{\bm x}+ \sum_{s=1}^Np^s (\bm q^s)^\top\bm y^s \\
\text{s.t.}\quad &\bm W\bm y^s=\bm h^s-\bm T^s\bar{\bm x} &&\forall s=1,\ldots,N \\
&\bm y^s\geq\bm 0 &&\forall s=1,\ldots,N.
\end{align*}
\end{subequations}
Since the first-stage decisions are fixed to $\bar{\bm x}$, it follows that:
\begin{equation*}
\mathrm{EEV} \geq v^*.
\end{equation*}

A related approach is the \textit{Expected Value of Reference Scenario} (EVRS, see \cite{BirLou2011}), which evaluates the first-stage solution obtained by solving a deterministic problem associated with a selected reference scenario. This construction can be generalized by considering a subset of $r$ reference scenarios, solving the corresponding reduced stochastic programming problem, and evaluating its optimal first-stage solution with respect to the original probability distribution. The resulting upper bound is denoted by $\mathrm{EVRS}_r$.

Within the refinement chain framework, upper bounds can be constructed by exploiting the optimal first-stage solutions of the subproblems associated with the scenario groups. Let $\bm x_i^{(j)}$ denote the optimal first-stage solution of subproblem \eqref{eq:group_subproblem} associated with subset $\Xi_i^{(j)}$ and probability distribution $P_i^{(j)}$ at the refinement level $j$. An upper bound is then obtained by fixing $\bm x_i^{(j)}$ in the original stochastic program \eqref{eq:DEP} and solving the resulting problem. Let $v_i^{(j)}$ denote its optimal objective value. By considering all $m_j$ subproblems at refinement level $j$, the \textit{Expectation of Subproblem Expected Value} at level $j$ ($\mathrm{ESEV}^{(j)}$, see \cite{MagAllBer2016}) is defined as:
\begin{equation} \label{eq:ESEV}
\mathrm{ESEV}^{(j)}:= \min_{i=1,\ldots,m_j} v_i^{(j)}.
\end{equation}
Thus, $\mathrm{ESEV}^{(j)}$ corresponds to the best upper bound obtained by evaluating the optimal first-stage solutions of the subproblems at refinement level $j$. Consequently, it holds that:
\begin{equation}\label{ineq_ESEV}
\mathrm{ESEV}^{(j)} \geq v^* \qquad \forall j=1,\ldots,J.
\end{equation}
Since the top level $J$ consists of a single subproblem that coincides with the original stochastic program, it follows that $\mathrm{ESEV}^{(J)}=v^*$.

A potential limitation of this approach arises in the absence of \textit{relatively complete recourse}, i.e., when some feasible first-stage decisions lead to infeasible recourse problems for certain scenarios. In this case, the first-stage solutions obtained from the group subproblems may not be feasible for the original stochastic program. For such solutions, the corresponding expected objective values are set to $+\infty$, and inequality \eqref{ineq_ESEV} remains trivially satisfied. Consequently, assuming that the recourse problems are bounded whenever feasible, $\mathrm{ESEV}^{(j)}$ provides a finite upper bound if and only if at least one of the first-stage solutions obtained at level $j$ admits feasible recourse for all scenarios. Additionally, unlike the lower bounds associated with a refinement chain, which are guaranteed to improve monotonically across successive levels (see \eqref{eq:monotonic_chain_LB}), the upper bounds $\mathrm{ESEV}^{(j)}$ do not necessarily exhibit monotonic behavior. 

Finally, when the scenario groups share a common subset of $r$ reference scenarios, and the first-stage solution of the problem defined by the reference scenarios alone is also included among the candidates in \eqref{eq:ESEV}, it holds that (see \cite{MagAllBer2016}, Proposition 4.1):
\begin{equation*}
    \mathrm{EVRS}_r \geq \mathrm{ESEV}^{(j)} \geq v^*.
\end{equation*}

The following example illustrates the construction of upper bounds based on the EEV and ESEV approaches, highlighting the potential difficulties arising from the absence of relatively complete recourse.

\begin{example}
Consider the two-stage stochastic optimization problem introduced in Example \ref{example_LB_refchain}, with the same scenario probabilities. To compute the EEV, we replace the stochastic parameter $\bm\xi$ with its expected value $\bar{\bm\xi}=\mathbb{E}_P[\bm\xi]$ and solve the corresponding EV problem:
\begin{equation*}
\begin{aligned}
\min_{x,y_1,y_2} \quad & -x-2y_1-y_2 \\
\text{s.t.}\quad & y_1+2y_2-1.1x=1.85\\
& 0\leq x\leq 10\\
& y_1,y_2\geq 0.
\end{aligned}
\end{equation*}
The optimal first-stage solution is $\bar{x}=10$. However, fixing $\bar{x}$ in the original stochastic program \eqref{example_problem_LB_refchain} yields an infeasible problem, since the constraint associated with scenario $\bm\xi^5$ cannot be satisfied, given the non-negativity requirements on the recourse variables. Consequently:
\begin{equation*}
\mathrm{EEV}=+\infty.
\end{equation*}

To compute the upper bounds $\mathrm{ESEV}^{(j)}$, we now consider a refinement chain consisting of three levels with disjoint scenario groups, rather than the groups considered in Example \ref{example_LB_refchain}, to illustrate an alternative scenario grouping strategy:
\begin{equation*}
\begin{array}{ccc}
     \text{Level } j & \big\{\Xi_{i}^{(j)}\big\}_{i=1}^{m_j} \\[1.5ex]
     3 & \Xi_1^{(3)}=\Xi_N & \big(\{\bm \xi^{1},\bm \xi^{2},\bm \xi^{3},\bm \xi^{4},\bm \xi^{5}\}\big)\\[1.5ex]
     2 & \big(\Xi_{1}^{(2)},\Xi_{2}^{(2)}\big) & \big(\{\bm \xi^{1},\bm \xi^{2},\bm \xi^{3}\},\{\bm \xi^{4},\bm \xi^{5}\}\big)\\[1.5ex]
     1 & \big(\Xi_{1}^{(1)},\Xi_{2}^{(1)},\Xi_{3}^{(1)},\Xi_{4}^{(1)}\big) & \big(\{\bm \xi^{1},\bm \xi^{2}\},\{\bm \xi^{3}\},\{\bm \xi^{4}\},\{\bm \xi^{5}\}\big)
\end{array}
\end{equation*}

At level $1$, consider the first subset $\Xi_1^{(1)}=\{\bm\xi^1,\bm\xi^2\}$. The corresponding subproblem is given by:
\begin{equation*}
\begin{aligned}
\min_{x,y_1^s,y_2^s}\quad &-x+\frac{6}{7}(-2y_1^1-y_2^1) +\frac{1}{7}(-2y_1^2-y_2^2)\\
\text{s.t.}\quad &y_1^1+2y_2^1=1+2x\\
&y_1^2+2y_2^2=6-x\\
&0\leq x\leq 10\\
&y_1^s,y_2^s\geq 0 \qquad \forall s=1,2,
\end{aligned}
\end{equation*}
whose optimal first-stage solution is $x_1^{(1)}=6$. However, this solution does not admit feasible recourse decisions for scenario $\bm\xi^5$ in the original stochastic program. Therefore, its evaluation with respect to the original probability distribution yields $v_1^{(1)}=+\infty$.

Repeating the same procedure for the remaining subproblems at level $1$ yields:
\begin{equation*}
v_1^{(1)}=v_2^{(1)}=v_3^{(1)}=+\infty, \qquad v_4^{(1)}=-3.7.
\end{equation*}
Hence, according to \eqref{eq:ESEV}, the upper bound at level $1$ is given by:
\begin{equation*}
\mathrm{ESEV}^{(1)} =\min\{+\infty,+\infty,+\infty,-3.7\} =-3.7.
\end{equation*}

At level $2$, the corresponding upper bound is:
\begin{equation*}
\mathrm{ESEV}^{(2)} =\min\{+\infty,-5.3\} =-5.3,
\end{equation*}
while, at level $3$, the single subproblem coincides with the original stochastic program, yielding:
\begin{equation*}
\mathrm{ESEV}^{(3)}=v^*=-5.3.
\end{equation*}

\end{example}

As previously noted, a potential limitation of the EEV and EVRS approaches is that the first-stage solutions obtained from the corresponding reduced problems may not admit feasible recourse decisions for all scenarios. Nevertheless, even when these solutions cannot be directly implemented in the original stochastic program, their structure may provide useful information for constructing feasible first-stage solutions. In this direction, the \textit{Expected Skeleton Solution Value} approach (ESSV), proposed in \cite{maggioni2012analyzing}, exploits the structure of an optimal solution of the EV problem by fixing at zero, or at their lower bounds, the first-stage variables that attain these values in the deterministic solution. Unlike the EEV approach, which fixes all first-stage variables, the ESSV approach fixes only a subset of them, allowing the remaining variables to be optimized within the original stochastic programming problem. Solving the resulting restricted stochastic program yields an upper bound on $v^*$. An extension of this approach is provided by the \textit{Reduced Costs-based Variable Fixing} approach (RCVF) (see \cite{crainic2025reduced}), which additionally exploits the reduced costs of nonbasic variables in the optimal solution of the EV problem. By selectively fixing variables with relatively high reduced costs, the RCVF approach aims to reduce the size of the original stochastic programming problem while preserving the flexibility of the remaining first-stage decisions.

\section{Bounds for multi-stage stochastic programs} \label{sec_multistage_bounds}

Multi-stage stochastic programming extends the two-stage framework by considering sequential decisions over a finite planning horizon, where uncertainty is progressively revealed and decisions must be adapted to the information available at each stage (see, e.g., \cite{PflugPichler2014}). The resulting optimization problems are often computationally intractable, particularly when the number of stages and possible realizations of uncertainty increases. Several bounding techniques have therefore been proposed in the literature to construct tractable approximations providing lower and upper bounds on the optimal objective value.

For the sake of simplicity, we consider the scenario-based formulation of a multi-stage stochastic program rather than its general nested formulation (see, e.g., \cite{shapiro2021lectures} for further details). Let $\mathcal{T}=\{0,\ldots,T\}$ denote a finite planning horizon and let $\{\bm\xi_t\}_{t\in\mathcal{T}}$ be a stochastic process, where $\bm\xi_t$ represents the uncertain parameters revealed at the beginning of stage $t$, before the corresponding decisions are made. Without loss of generality, we assume that $\bm\xi_0$ is deterministic. Let $\mathcal{S}=\{1,\ldots,N\}$ denote the set of scenario indices, with associated scenario probabilities $p^s>0$, $s\in\mathcal{S}$, such that $\sum_{s\in\mathcal{S}}p^s=1$. Each scenario $s\in\mathcal{S}$ describes a possible realization $\bm{\xi}^s=(\bm{\xi}_0^s,\ldots,\bm{\xi}_T^s)$ of the stochastic process over the entire planning horizon.

A multi-stage stochastic linear program can then be represented through the following deterministic equivalent formulation:
\begin{subequations}\label{eq:multistage_DEP}
\begin{align}
\min_{\bm x_0,\{\bm x_t^s\}_{t,s}} \quad & \bm c_0^\top \bm x_0 + \sum_{s\in\mathcal{S}}p^s \left( \sum_{t=1}^{T}(\bm c_t^s)^\top\bm x_t^s \right) \\
\text{s.t.}\quad & \bm A_0\bm x_0=\bm b_0 \\
& \bm W_1^s\bm x_1^s + \bm T_0^s\bm x_0 =\bm b_1^s && \forall s\in\mathcal{S} \\
& \bm W_t^s\bm x_t^s + \bm T_{t-1}^s\bm x_{t-1}^s =\bm b_t^s && \forall t=2,\ldots,T,\;s\in\mathcal{S} \\
& \bm x_t^s=\bm x_t^{s'} && \forall t=1,\ldots,T,\; s,s'\in\mathcal{S}: \bm\xi_{[t]}^s=\bm\xi_{[t]}^{s'} \label{eq:nonanticipativity} \\
& \bm x_0\geq\bm 0 \label{eq:multi-stage_domain1}\\
& \bm x_t^s\geq\bm 0 && \forall t=1,\ldots,T,\;s\in\mathcal{S} \label{eq:multi-stage_domain2}.
\end{align}
\end{subequations}

Here, $\bm x_0$ denotes the first-stage decision variables, while $\bm x_t^s$ represents the decision at stage $t$ under scenario $s$, for $t=1,\ldots,T$ and $s \in \mathcal{S}$. Moreover, $\bm\xi_{[t]}^s=(\bm\xi_0^s,\ldots,\bm\xi_t^s)$ denotes the history of uncertainty observed up to stage $t$ under scenario $s\in \mathcal{S}$. The non-anticipativity constraints \eqref{eq:nonanticipativity} ensure that scenarios sharing the same history of uncertainty lead to the same decisions at the corresponding stage. Constraints \eqref{eq:multi-stage_domain1}--\eqref{eq:multi-stage_domain2} impose non-negativity restrictions on the decision variables, although the formulation can be extended to accommodate mixed-integer decision variables.

The main computational difficulty associated with problem \eqref{eq:multistage_DEP} arises from the potentially exponential growth of the scenario tree with the number of stages. Although several bounding techniques discussed in Sections \ref{sec_bounds_distr_funct} and \ref{sec_scenario_grouping} can be extended to the multi-stage setting, additional considerations arise from the sequential nature of the decision-making process and the progressive revelation of uncertainty. In particular, the construction of suitable approximations must account not only for the probability distribution of the stochastic process but also for its underlying information structure.

Scenario grouping techniques discussed in Section \ref{sec_scenario_grouping} can be naturally extended to multi-stage stochastic programs. The underlying idea is to decompose the original scenario tree into smaller subproblems by relaxing selected non-anticipativity constraints. The optimal objective values of these subproblems can then be combined using suitable weights to obtain lower bounds on the optimal objective value of the original stochastic program. In this context, the idea of constructing scenario-pair subproblems, originally proposed by \cite{Birge1982} for two-stage stochastic programs, was subsequently generalized to multi-stage stochastic linear programs by \cite{MagAllBer2014}. Building on this approach, \cite{MagAllBer2016} extended the methodology to multi-stage mixed-integer stochastic linear programs by constructing scenario groups that combine a common subset of reference scenarios with additional scenarios. The authors established monotonicity properties for the resulting sequences of lower bounds with respect to both the number of reference scenarios and the size of the scenario groups. A related contribution was proposed by \cite{SandikciOzaltin2017}, who developed a scalable bounding method exploiting the structure of the scenario tree to construct smaller and computationally tractable subproblems. The refinement chain framework proposed in \cite{MagPfl2016}, previously discussed in Section \ref{sec_scenario_grouping}, also applies to multi-stage stochastic programs, allowing monotonic sequences of lower bounds to be derived through hierarchically organized scenario groups. Further developments have investigated alternative strategies for constructing lower bounds based on scenario partitioning. In particular, \cite{BakirBolandDandurandErera2020} combined scenario partitioning with dual bounding techniques to address large-scale instances. Scenario grouping techniques have also been extended to risk-averse multi-stage stochastic programs. In this direction, \cite{MAHMUTOGULLARI2018595} investigated bounding techniques for multi-stage mixed-integer stochastic programs involving a dynamic risk functional based on a convex combination of expectation and Conditional Value-at-Risk. The proposed approach exploits different scenario partitioning strategies and suitable approximations of the underlying risk functional. Similarly to the two-stage setting, all these approaches involve a trade-off between the tightness of the resulting lower bounds and the computational effort required to solve the corresponding subproblems. This trade-off becomes particularly relevant in the multi-stage setting due to the potentially exponential growth of the scenario tree.

An alternative class of bounding techniques relies on distributional approximations of the stochastic process, extending the approaches discussed in Section \ref{sec_distributional_approximation} to the multi-stage setting. While the underlying principles remain the same, the construction of suitable approximating distributions becomes more challenging due to the sequential revelation of uncertainty. Several contributions in the literature have addressed these issues by exploiting barycentric approximation techniques (see, e.g., \cite{FrauendorferSchurle2001,Kuhn2005,FraKuhSch2011}). In particular, \cite{MagPfl2019} developed a general framework for deriving guaranteed bounds for non-discrete multi-stage risk-averse stochastic optimization problems. The proposed framework establishes bounding results based on first-order and convex-order stochastic dominance under suitable structural assumptions on the stochastic process and the optimization problem. The following example illustrates how this approach can be used to construct lower and upper discrete approximations.

\begin{example} \label{example_stochastic_dominance_multistage}
Consider a stochastic process $\bm\xi=(\xi_1,\xi_2)$ consisting of two independent random variables, both uniformly distributed over $[0,1]$. This process can be associated with a three-stage stochastic programming problem consisting of an initial deterministic stage followed by two stages at which uncertainty is revealed. We start by partitioning the support $[0,1]\times [0,1]$ into nine squares $A_{i,j}$ defined by the following vertices:
\begin{equation*}
        A_{i,j} := \left[\left( \frac{i-1}{3},\frac{j-1}{3}\right),\left( \frac{i-1}{3},\frac{j}{3}\right),\left( \frac{i}{3},\frac{j-1}{3}\right),\left( \frac{i}{3},\frac{j}{3}\right)\right], \qquad i,j=1,2,3.
\end{equation*}
By independence and uniformity, each square has probability:
\begin{equation*}
     P(A_{i,j})=\frac{1}{9}.
\end{equation*}

We first consider approximations based on first-order stochastic dominance. A lower approximation $\underline P^{\mathrm{FSD}}$ is obtained by concentrating the probability mass of each square at its lower-left vertex, yielding:
\begin{equation*}
    \underline P^{\mathrm{FSD}} = \frac{1}{9} \sum_{i=1}^{3}\sum_{j=1}^{3} \delta_{\left(\frac{i-1}{3},\frac{j-1}{3}\right)}.
\end{equation*}

Similarly, an upper approximation $\overline P^{\mathrm{FSD}}$ is obtained by concentrating the probability mass of each square at its upper-right vertex, yielding:
\begin{equation*}
    \overline P^{\mathrm{FSD}} = \frac{1}{9} \sum_{i=1}^{3}\sum_{j=1}^{3} \delta_{(i/3,j/3)}.
\end{equation*}

By construction, the resulting discrete distributions satisfy:
\begin{equation*}
    \underline P^{\mathrm{FSD}} \preceq_{\mathrm{FSD}} P \preceq_{\mathrm{FSD}} \overline P^{\mathrm{FSD}}.
\end{equation*}
Here, \emph{lower} and \emph{upper} refer to the stochastic order between distributions; which of the two yields the lower bound on the optimal value depends on the monotonicity of the cost function.
We now consider approximations based on convex-order stochastic dominance. A lower approximation is obtained by concentrating the probability mass of each square at its conditional barycenter, given by:
\begin{equation*}
    z^{i,j}= \mathbb{E}\left[ \boldsymbol{\xi} \mid \boldsymbol{\xi}\in A_{i,j} \right] = \left( \frac{2i-1}{6}, \frac{2j-1}{6} \right), \qquad i,j=1,2,3.
\end{equation*}
The resulting discrete distribution is therefore defined as:
\begin{equation*}
    \underline P^{\mathrm{CXD}} = \frac{1}{9} \sum_{i=1}^{3}\sum_{j=1}^{3} \delta_{\left(\frac{2i-1}{6},\frac{2j-1}{6}\right)}.
\end{equation*}

To construct an upper approximation based on convex-order stochastic dominance, the probability mass of each square is redistributed among its four vertices according to the Edmundson--Madansky construction discussed in Section \ref{sec_distributional_approximation} (see \eqref{eq:edmundsonmadanskycoefficients}). More specifically, each realization $(u,v)\in A_{i,j}$ is expressed as a convex combination of the four vertices of $A_{i,j}$, with weights obtained as products of the corresponding one-dimensional interpolation coefficients. For the uniform distribution considered here, the resulting discrete approximation is given by:
\begin{equation*}
    \overline P^{\mathrm{CXD}} = \sum_{i=0}^{3}\sum_{j=0}^{3} w_iw_j\, \delta_{(i/3,j/3)},
\end{equation*}
where:
\begin{equation*}
    w_0=w_3=\frac{1}{6}, \qquad w_1=w_2=\frac{1}{3}.
\end{equation*}

Consequently, the original distribution is bounded in the sense of convex-order stochastic dominance by the two discrete approximations:
\begin{equation*}
    \underline P^{\mathrm{CXD}} \preceq_{\mathrm{CXD}} P \preceq_{\mathrm{CXD}} \overline P^{\mathrm{CXD}}.
\end{equation*}

Figure \ref{fig:dominance_independent} illustrates the four discrete approximations obtained using first-order and convex-order stochastic dominance. Figure \ref{fig:convex_upper_tree} presents the scenario tree associated with the convex-order upper approximation, together with the corresponding scenario probabilities. Similar scenario trees can be constructed for the other three approximations.

\begin{figure}[htbp]
\centering
\begin{tikzpicture}[
    scale=0.9,transform shape,
    every node/.style={font=\scriptsize}
]

\def\S{3}
\def\dx{5}
\def\dy{5}

\def\R{0.48}
\def\L{0.85}

\newcommand{\basepanel}[3]{
    \begin{scope}[shift={(#1,#2)}]

        \draw[black] (0,0) rectangle (\S,\S);

        \draw[gray,dashed]
            (1,0)--(1,3)
            (2,0)--(2,3)
            (0,1)--(3,1)
            (0,2)--(3,2);

        \foreach \t/\lab in {
            0/0,
            1/{\frac13},
            2/{\frac23},
            3/1
        }{
            \draw (\t,0)--(\t,-0.06);
            \node[below] at (\t,-0.08) {$\lab$};

            \draw (0,\t)--(-0.06,\t);
            \node[left] at (-0.08,\t) {$\lab$};
        }

        \node[below] at (1.5,-0.5) {$\xi_1$};
        \node[rotate=90] at (-0.75,1.5) {$\xi_2$};

        \node[font=\small,align=center]
            at (1.5,3.48) {#3};

    \end{scope}
}

\newcommand{\lowerpoint}[3]{
    \pgfmathsetmacro{\side}{\L*sqrt(#3)}
    \draw[black,thick,fill=black]
        ({#1-\side/2},{#2-\side/2})
        rectangle
        ({#1+\side/2},{#2+\side/2});
}

\newcommand{\upperpoint}[3]{
    \pgfmathsetmacro{\rad}{\R*sqrt(#3)}
    \filldraw[black]
        (#1,#2) circle (\rad);
}

\basepanel{0}{\dy}{}

\begin{scope}[shift={(0,\dy)}]

    \foreach \x in {0,1,2}{
        \foreach \y in {0,1,2}{
            \lowerpoint{\x}{\y}{1/9}
        }
    }

\end{scope}

\basepanel{\dx}{\dy}{ }

\begin{scope}[shift={(\dx,\dy)}]

    \foreach \x in {1,2,3}{
        \foreach \y in {1,2,3}{
            \upperpoint{\x}{\y}{1/9}
        }
    }

\end{scope}

\basepanel{0}{0}{ }

\begin{scope}

    \foreach \x in {0.5,1.5,2.5}{
        \foreach \y in {0.5,1.5,2.5}{
            \lowerpoint{\x}{\y}{1/9}
        }
    }

\end{scope}

\basepanel{\dx}{0}{ }

\begin{scope}[shift={(\dx,0)}]

    \foreach \i in {0,1,2,3}{
        \foreach \j in {0,1,2,3}{

            \pgfmathsetmacro{\wi}{
                ifthenelse(\i==0 || \i==3,1/6,1/3)
            }

            \pgfmathsetmacro{\wj}{
                ifthenelse(\j==0 || \j==3,1/6,1/3)
            }

            \pgfmathsetmacro{\p}{\wi*\wj}

            \upperpoint{\i}{\j}{\p}
        }
    }

\end{scope}

\node[font=\normalsize]
    at ({(\dx+\S)/2},{\dy+\S+0.65})
    {First-order stochastic dominance};

\node[font=\normalsize]
    at ({(\dx+\S)/2},{\S+0.65})
    {Convex-order stochastic dominance};

\end{tikzpicture}

\caption{Example \ref{example_stochastic_dominance_multistage}: lower (left panels) and upper (right panels) approximations based on first-order and convex-order stochastic dominance. Marker areas are proportional to their probabilities.}

\label{fig:dominance_independent}
\end{figure}
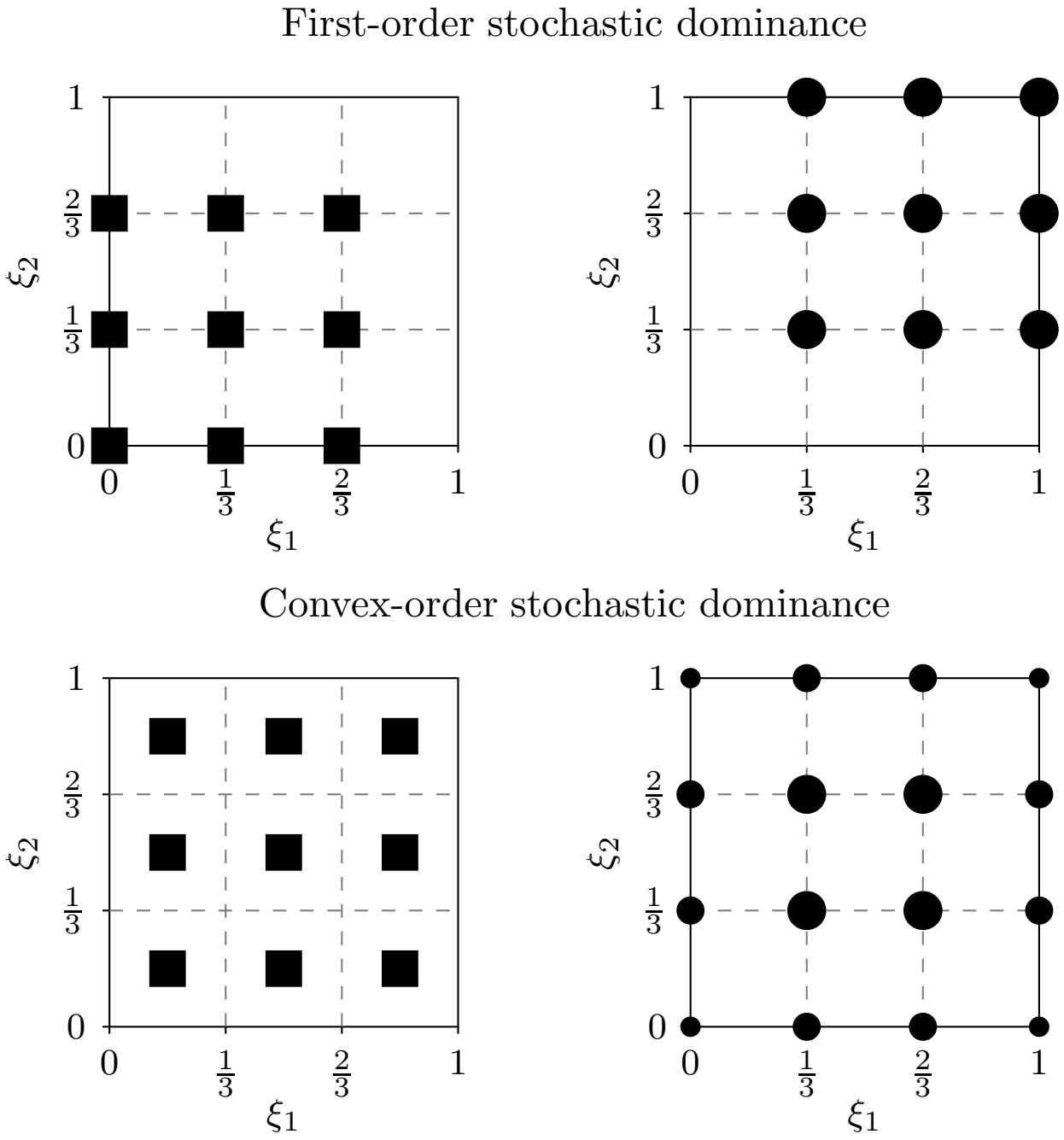

\begin{figure}[htbp]
\centering

\begin{tikzpicture}[
scale=0.9,
transform shape,
    x=1cm,
    y=1cm,
    every node/.style={font=\scriptsize}
]

\def\xroot{0}
\def\xstageone{3.3}
\def\xstagetwo{6.6}

\def\xprobzero{7.5}
\def\probscale{15}

\def\leafsep{0.35}
\def\groupsep{0.1}


\coordinate (root) at (\xroot,0);

\foreach \i in {0,1,2,3} {

    \pgfmathsetmacro{\groupcenter}{
        (1.5-\i)*(4*\leafsep+\groupsep)
    }

    \coordinate (s1-\i)
        at (\xstageone,\groupcenter);

    \draw[black,thin]
        (root) -- (s1-\i);

    \foreach \j in {0,1,2,3} {

        \pgfmathsetmacro{\yleaf}{
            \groupcenter+(1.5-\j)*\leafsep
        }

        \coordinate (s2-\i-\j)
            at (\xstagetwo,\yleaf);

        \draw[black,thin]
            (s1-\i) -- (s2-\i-\j);
    }
}


\pgfmathsetmacro{\ytop}{
    1.5*(4*\leafsep+\groupsep)
    +1.5*\leafsep+0.5
}

\pgfmathsetmacro{\ybottom}{-\ytop}

\pgfmathsetmacro{\xprobmax}{
    \xprobzero+\probscale/9
}

\draw[black,thin]
    (\xprobzero,\ybottom)
    rectangle
    (\xprobmax+0.35,\ytop);

\foreach \p/\lab in {
    0/0,
    {1/36}/{\frac{1}{36}},
    {1/18}/{\frac{1}{18}},
    {1/9}/{\frac{1}{9}}
}{
    \pgfmathsetmacro{\xp}{
        \xprobzero+\probscale*(\p)
    }

    \draw[black]
        (\xp,\ybottom)
        -- (\xp,\ybottom-0.08);

    \node[below] at (\xp,\ybottom-0.12)
        {$\lab$};
}

\foreach \i in {0,1,2,3} {

    \pgfmathsetmacro{\groupcenter}{
        (1.5-\i)*(4*\leafsep+\groupsep)
    }

    \foreach \j in {0,1,2,3} {

        \pgfmathsetmacro{\yleaf}{
            \groupcenter+(1.5-\j)*\leafsep
        }

        \pgfmathsetmacro{\wi}{
            ifthenelse(\i==0 || \i==3,1/6,1/3)
        }

        \pgfmathsetmacro{\wj}{
            ifthenelse(\j==0 || \j==3,1/6,1/3)
        }

        \pgfmathsetmacro{\p}{\wi*\wj}

        \pgfmathsetmacro{\xp}{
            \xprobzero+\probscale*\p
        }

        \draw[black,thick]
            (\xprobzero,\yleaf)
            -- (\xp,\yleaf);

        \draw[black,thick,fill=black]
            (\xp,\yleaf) circle (0.075);
    }
}


\node[font=\small]
    at (\xroot,\ytop+0.45)
    {Stage 1};

\node[font=\small]
    at (\xstageone,\ytop+0.45)
    {Stage 2};

\node[font=\small]
    at (\xstagetwo,\ytop+0.45)
    {Stage 3};

\node[font=\small]
    at ({(\xprobzero+\xprobmax)/2+0.2},\ytop+0.45)
    {Probabilities};

\node[font=\small]
    at (\xstageone,\ybottom-0.45)
    {$\overline{\xi}_1$};

\node[font=\small]
    at (\xstagetwo,\ybottom-0.45)
    {$\overline{\xi}_2$};

\end{tikzpicture}

\caption{Example \ref{example_stochastic_dominance_multistage}: scenario tree (left panel) and associated scenario probabilities (right panel) for the convex-order upper approximation.} \label{fig:convex_upper_tree}

\end{figure}
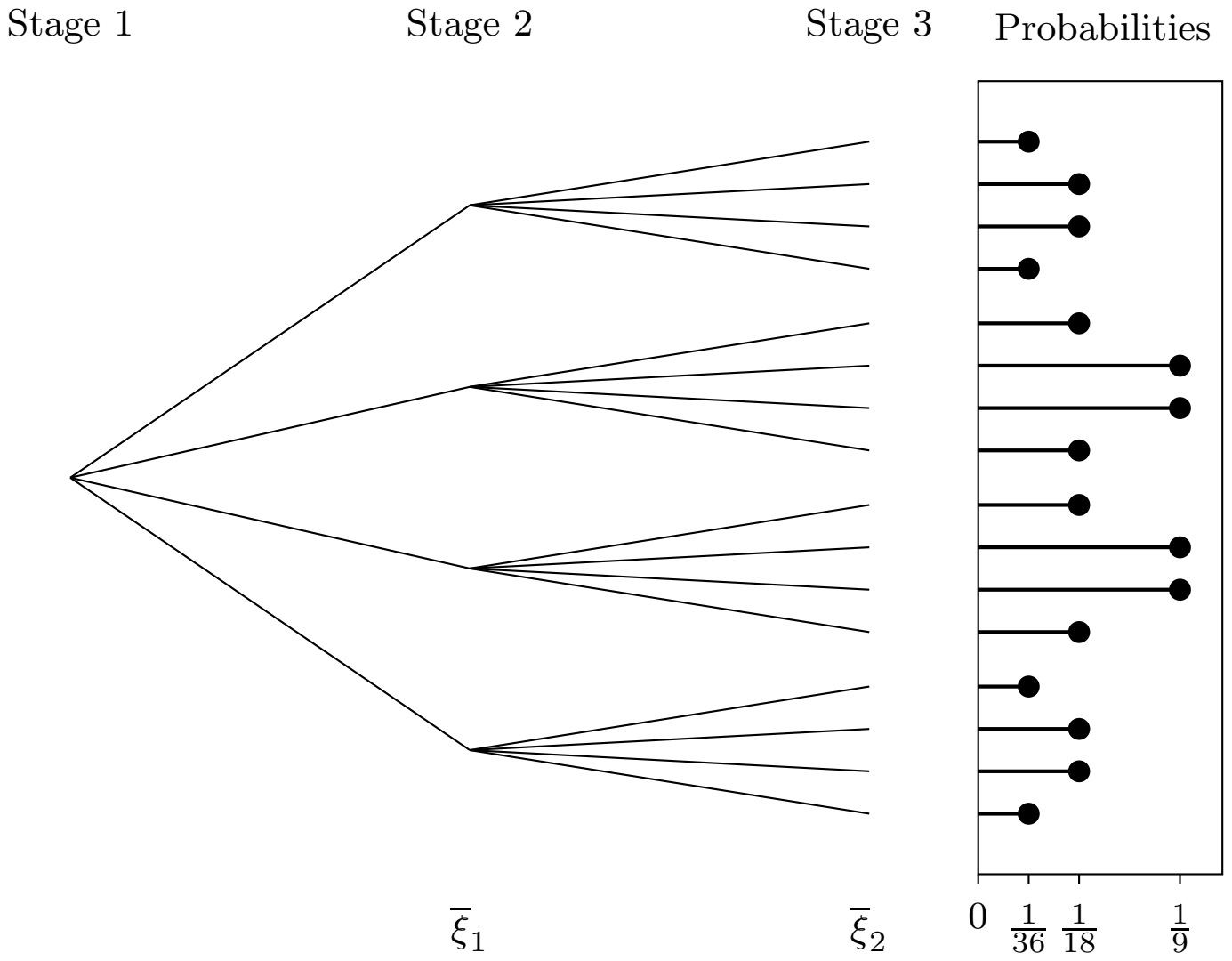

\end{example}

In Example \ref{example_stochastic_dominance_multistage}, the independence of the random variables simplifies the construction of the approximating stochastic processes. When the random variables are dependent, additional considerations arise from the conditional distributions of the stochastic process and its underlying information structure. In particular, suitable conditions must be satisfied to ensure that the resulting approximations provide valid bounds on the optimal objective value of the multi-stage stochastic program. For further details, we refer the reader to \cite{MagPfl2019}. Moreover, in this example, the probabilities and conditional barycenters associated with the discrete approximations are computed analytically. In more general settings, where it is not possible to handle  the underlying probability distributions analytically, samples generated from the stochastic process can be used to estimate these quantities.

\paragraph{Upper bounds for multi-stage stochastic programs} \label{sec_upperbounds_multistage}

Similarly to the two-stage setting, upper bounds for multi-stage stochastic programs can be derived by exploiting solutions obtained from reduced optimization problems. An extension of the classical EEV approach to the multi-stage setting was proposed by \cite{MagAllBer2014}, who introduced the concept of \textit{Expected result at stage $t$ by using the Expected Value solution} ($\mathrm{EEV}^t$), for $t=0,\ldots,T-1$. More specifically, $\mathrm{EEV}^t$ is defined as the optimal objective value of the original multi-stage stochastic program \eqref{eq:multistage_DEP} when the decision variables up to stage $t$ are fixed at the corresponding optimal values obtained by solving the deterministic problem associated with the average scenario, while the decisions at subsequent stages are reoptimized. As in the two-stage setting, fixing decisions at their deterministic solution values may lead to infeasibility, particularly as the number of stages at which decisions are fixed increases. Since the number of fixed decisions increases with $t$, the resulting upper bounds satisfy
\begin{equation*}
    \mathrm{EEV}^{T-1} \geq \cdots \geq \mathrm{EEV}^1 \geq \mathrm{EEV} \geq v^*,
\end{equation*}

where EEV$=$EEV$^0$. Similarly, the ESEV approach reviewed in Section \ref{sec_upperbounds} can be naturally extended to the multi-stage setting by fixing the first-stage decisions obtained from the subproblems associated with scenario groups and reoptimizing the decisions at all subsequent stages in the original stochastic program. Unlike in the two-stage setting, however, fixing the first-stage decisions does not generally lead to independent single-scenario recourse problems, since the non-anticipativity constraints at subsequent stages must still be enforced. Consequently, the evaluation of first-stage solutions obtained from reduced multi-stage stochastic programs may remain computationally challenging.

\section{Case study} \label{sec_numerical_example}

To illustrate and compare the performance of the bounding methods reviewed in this paper, we consider a mixed-integer variant of the multi-stage inventory management problem under uncertainty introduced in \cite{MagPfl2019} and subsequently extended in \cite{BayMagFacYan2024} and \cite{MagCavFac2026}. The problem concerns the planning of production quantities for a single product using machinery with limited production capacity over a finite planning horizon, in the presence of uncertain demand. At each production period, the decision maker determines whether to activate the machinery, incurring a fixed start-up cost, and the quantity to produce. Production and inventory management decisions are made sequentially as new information on demand becomes available, with the aim of minimizing the expected total net cost. Despite its relatively simple production and inventory structure, the sequential nature of decisions, the presence of binary variables, and the possibly large number of scenarios make this problem particularly suitable for investigating the quality and computational efficiency of different bounding techniques.

A detailed description of the problem, its mathematical formulation, and the instance generation procedure is provided in Appendices \ref{sec_numerical_example_pbdefinition}-\ref{sec_numerical_example_setting}. In our computational study, we consider a three-stage instance in which uncertainty is represented by a scenario tree with branching structure $(64,128)$, resulting in a total of $|\mathcal{S}|=8192$ equiprobable scenarios. Each of the 64 second-stage nodes is followed by the same set of 128 realizations of the third-stage uncertain parameters, thereby ensuring stagewise independence. All codes were implemented in Python (v.~3.12.2), and the optimization problems were solved using Gurobi (v.~11.0). All computational experiments were performed on a MacBook Pro (MacBookPro17.1) equipped with an 8-core Apple M1 processor and 16 GB of RAM.

The computational results are presented in Section~\ref{sec_numerical_example_results}, followed by a general discussion of the main findings in Section~\ref{sec_numerical_example_discussion}.

\subsection{Computational results} \label{sec_numerical_example_results}
We first investigate the lower and upper bounds obtained through the refinement chain approach, as proposed in \cite{MagPfl2016} and reviewed in Sections \ref{sec_scenario_grouping} and \ref{sec_multistage_bounds}. In this example, the refinement chain consists of nine levels and is constructed using a disjoint scenario grouping strategy. At each level, a lower bound is obtained by solving the corresponding scenario subproblems independently, while an upper bound is obtained through the ESEV approach, i.e., by evaluating the first-stage solutions of these subproblems in the original multi-stage stochastic program and selecting the one yielding the lowest objective value (see \eqref{eq:ESEV}).

We evaluate the performance of the resulting bounds in terms of their quality and computational efficiency. Throughout this section, bound quality is measured by the percentage deviation from the optimal objective value $v^*=-241.730$, while computational efficiency is assessed in terms of the computational time required to obtain each bound. Table~\ref{tab:refinement_results} in Appendix \ref{sec_detailed_numerical_results} reports the results obtained at each level of the refinement chain.

As established in \eqref{eq:monotonic_chain_LB}, the refinement chain approach yields a monotonic sequence of lower bounds. The weakest bound, corresponding to the wait-and-see bound, is obtained at the bottom level $j=1$ and exhibits a percentage deviation of approximately $11.985\%$ from the optimal objective value. As the refinement chain progresses, the number of subproblems decreases while their size increases, resulting in progressively tighter lower bounds. In particular, at level $j=5$, the percentage deviation is reduced to approximately $1.116\%$, while at level $j=8$ it is only $0.013\%$. Regarding computational efficiency, although subproblems of smaller cardinality are individually less computationally demanding, the large number of subproblems to be solved at the initial levels results in relatively high overall computational times. Consequently, the total computational time does not necessarily increase with the quality of the lower bounds. Regarding the upper bounds, remarkably accurate solutions are obtained at all levels of the refinement chain. In particular, the percentage deviation from the optimal objective value never exceeds $0.003\%$. Unlike the lower bounds, the upper bounds do not improve monotonically along the refinement chain, consistently with the properties of the ESEV approach discussed in the previous sections. Moreover, the computational time required to obtain the upper bounds increases considerably with the number of groups, since each first-stage solution obtained from a scenario subproblem must be evaluated in the original problem.

\begin{figure}[htbp]
    \centering
    \includegraphics[width=0.8\textwidth]{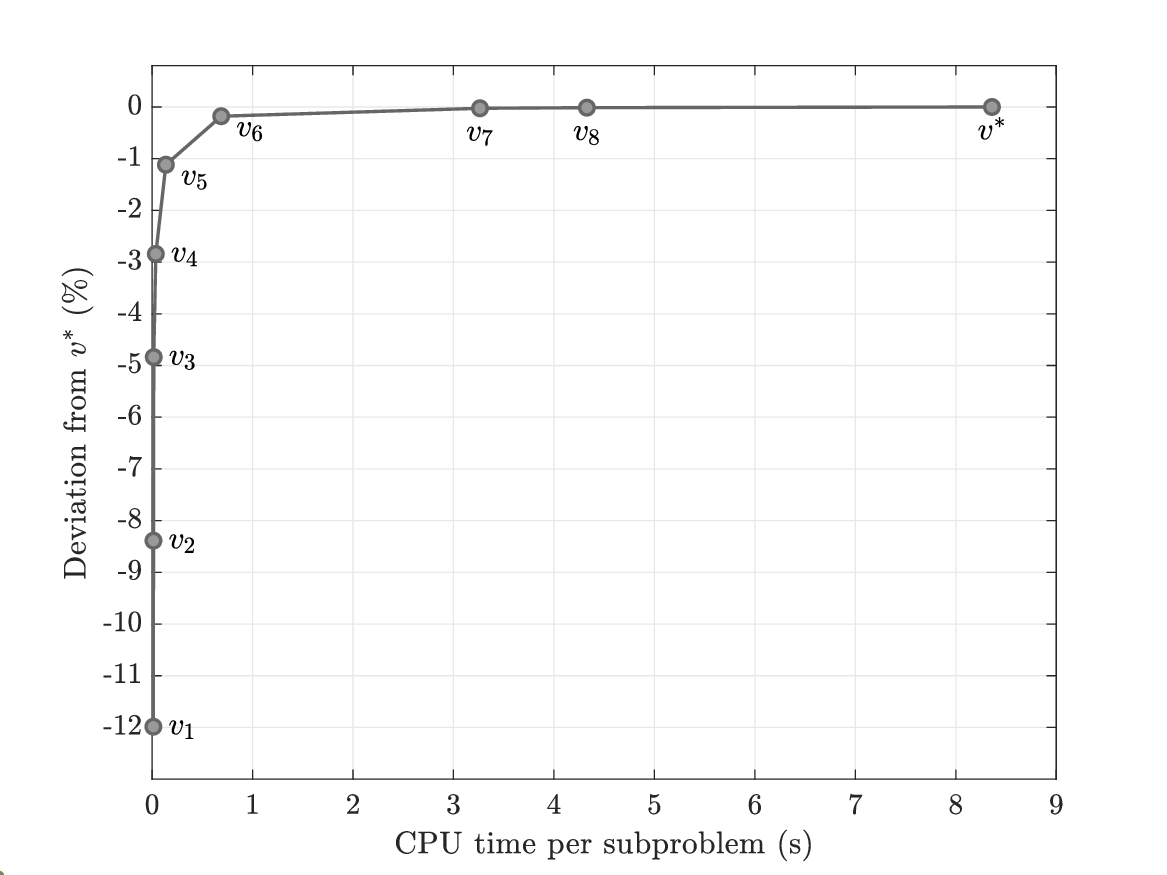}
    \caption{Percentage deviation from the optimal objective value $v^*$ as a function of the average CPU time per subproblem (see Table~\ref{tab:refinement_results}).}
    \label{fig:refinement_tradeoff}
\end{figure}

To further investigate the relationship between subproblem cardinality and computational effort, Figure~\ref{fig:refinement_tradeoff} shows the percentage deviation from the optimal objective value $v^*$ against the average computational time per subproblem across the different levels of the refinement chain. The figure highlights how progressively tighter lower bounds require solving larger and more computationally demanding subproblems. Nevertheless, since the subproblems at each level can be solved independently, the refinement chain naturally lends itself to parallel computation.

We now investigate the distributional approximation techniques based on first-order stochastic dominance and convex-order stochastic dominance, following \cite{MagPfl2019} and reviewed in Sections \ref{sec_distributional_approximation} and \ref{sec_multistage_bounds}. To construct these approximations, we consider several three-stage scenario trees obtained by discretizing the support of the uncertain demand vector. Specifically, we partition the support into $n_1\times n_2$ rectangular cells and assign to each cell the total probability mass of the scenarios falling within it. We denote the corresponding approximating tree by $T_{n_1,n_2}$, and consider increasingly fine discretizations, ranging from $T_{5,5}$ to $T_{200,200}$. The percentage deviations from the optimal objective value $v^*$ and computational times are reported in Tables \ref{tab:fsd_results} and \ref{tab:cxd_results} in Appendix \ref{sec_detailed_numerical_results}, for first-order and convex-order stochastic dominance, respectively. Since some cells contain no original scenarios, the actual number of scenarios in the approximating trees may be smaller than the nominal number associated with each discretization, namely $n_1n_2$ for both the lower and upper bounds based on first-order stochastic dominance and the lower bound based on convex-order stochastic dominance, and $(n_1+1)(n_2+1)$ for the upper bound based on convex-order stochastic dominance (see Figure~\ref{fig:dominance_independent}).

In problem \eqref{eq:inventory}, the optimal net cost is nonincreasing in the demand, since the selling prices exceed the external procurement costs ($r_t > e_t$) and the value of a unit kept in stock. Therefore, the lower bound is obtained by concentrating the probability mass of each cell at its upper-right vertex ($\overline{P}^{\mathrm{FSD}}$), and the upper bound by concentrating it at its lower-left vertex ($\underline{P}^{\mathrm{FSD}}$).
Regarding first-order stochastic dominance, the coarsest discretization, $T_{5,5}$, provides the weakest bounds, with percentage deviations of $-25.005\%$ and $26.285\%$ for the lower and upper bounds, respectively. As the discretization becomes finer, both bounds improve, progressively approaching the optimal objective value $v^*$. In particular, for the finest discretization considered, $T_{200,200}$, the percentage deviations decrease to $-0.640\%$ and $0.632\%$, respectively. Although this improvement is accompanied by an increase in computational effort, even the finest discretization requires less than $0.7$ seconds to solve each approximating problem.

Regarding convex-order stochastic dominance, we remark that, in the linear relaxation of problem \eqref{eq:inventory}, where the binary activation variables are relaxed to take values in $[0,1]$, the value functions are convex in the demand under stagewise independence. Hence, for the relaxed problem, the convex-order discretizations provide guaranteed lower and upper bounds on its optimal value. This property does not necessarily extend to the mixed-integer problem considered here, since the binary decisions may destroy convexity. Therefore, the values obtained with the convex-order discretizations are not guaranteed bounds, and we refer to them as lower and upper \emph{approximations} of $v^*$. Nevertheless, in all the tested discretizations they bracket the optimal value, and they are considerably more accurate than the first-order stochastic dominance bounds, even with relatively coarse discretizations. In particular,for the coarsest discretization, $T_{5,5}$, the percentage deviations of the lower and upper approximations are $-0.603\%$ and $0.605\%$, respectively. These deviations are already smaller in absolute value than those obtained with the finest first-order stochastic dominance discretization. As the discretization becomes finer, both approximations generally approach $v^*$. For the finest discretization considered, $T_{100,100}$, the percentage deviations decrease in absolute value to $0.0006\%$ and $0.002\%$, respectively, with computational times below 0.5 seconds.

\begin{figure}[htbp]
    \centering

    \begin{subfigure}{\textwidth}
        \centering
        \includegraphics[width=\textwidth]{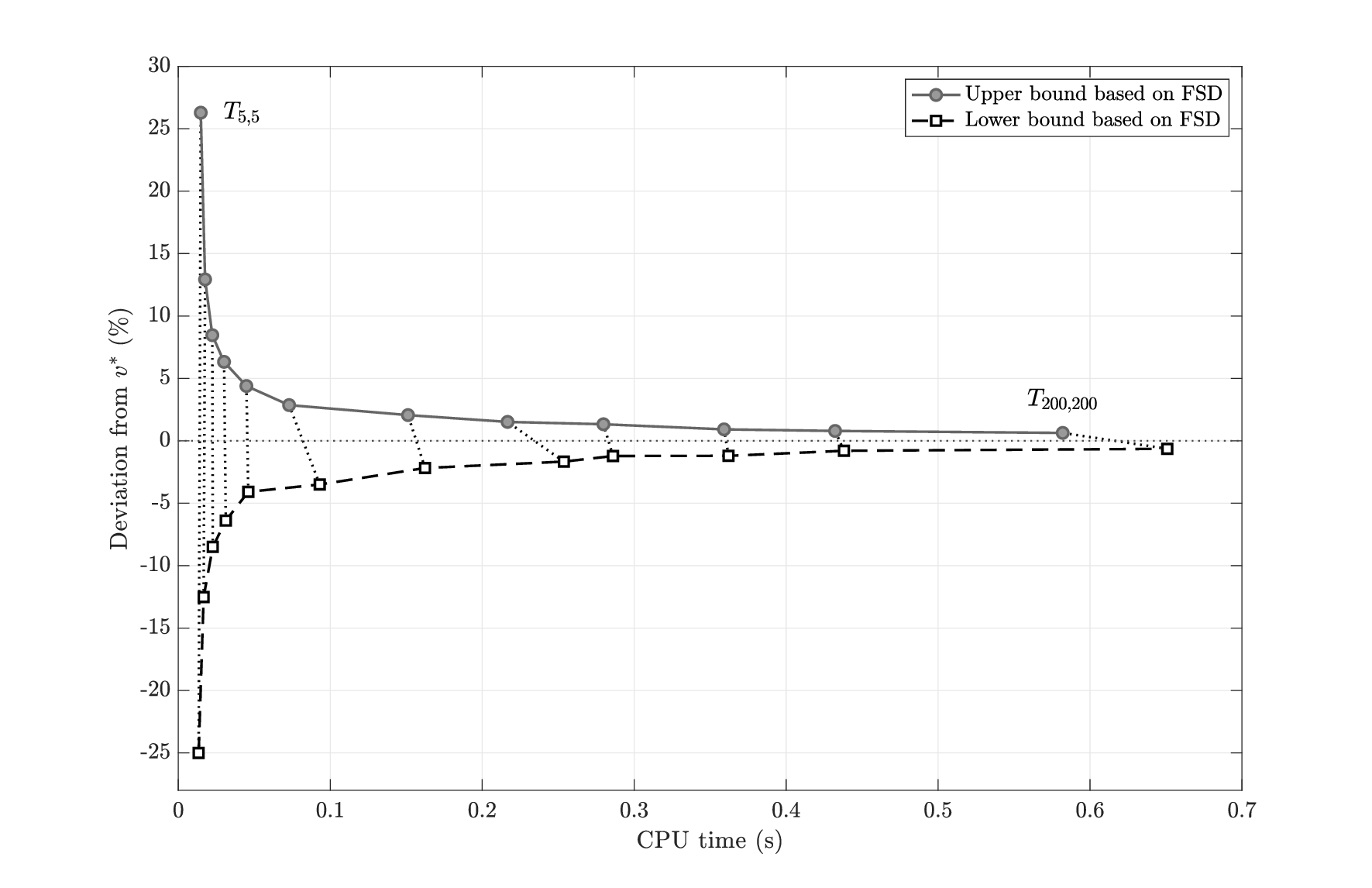}
        \caption{First-order stochastic dominance.}
        \label{fig:fsd_tradeoff}
    \end{subfigure}

    \medskip

    \begin{subfigure}{\textwidth}
        \centering
        \includegraphics[width=\textwidth]{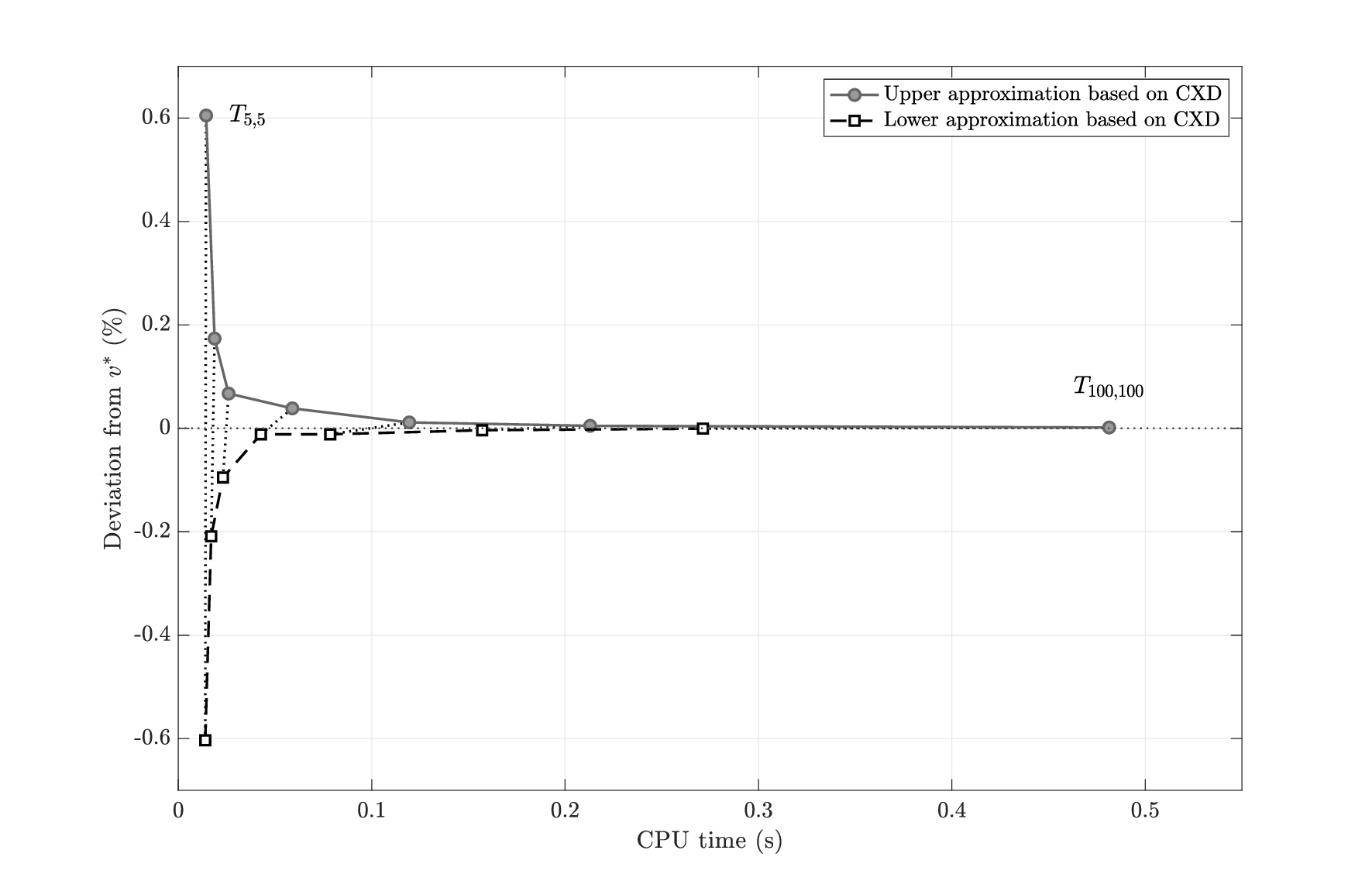}
        \caption{Convex-order stochastic dominance.}
        \label{fig:cxd_tradeoff}
    \end{subfigure}

    \caption{Percentage deviations from the optimal objective value as a function of CPU time for the approaches based on first-order and convex-order stochastic dominance (see Tables~\ref{tab:fsd_results} and~\ref{tab:cxd_results}).}
    \label{fig:stochastic_dominance_tradeoff}
\end{figure}

Figure~\ref{fig:stochastic_dominance_tradeoff} illustrates the trade-off between computational time and accuracy for both first-order and convex-order stochastic dominance. In both cases, progressively finer discretizations generally yield more accurate values at the expense of increasing computational times. However, convex-order stochastic dominance achieves substantially smaller percentage deviations from the optimal objective value, even for relatively coarse discretizations.

\subsection{Discussion} \label{sec_numerical_example_discussion}

In this paper, we have considered a specific multi-stage mixed-integer stochastic programming problem to illustrate some of the reviewed bounding techniques. Although the computational results are specific to the instance under consideration, some broader observations can be drawn.

First, the numerical results highlight a trade-off between bound quality and computational effort. While stochastic dominance-based schemes exhibit particularly favorable computational performance in the case study, their scalability may become an issue as the number of decision stages and the dimensionality of the uncertain parameters increase. Indeed, the number of scenarios in the approximating trees may grow rapidly, potentially making even the approximating problems computationally intractable. Moreover, the construction of suitable approximating distributions may become increasingly challenging when dealing with high-dimensional and irregularly shaped supports. Refinement chain approaches, on the other hand, allow the size of the individual subproblems to be controlled through the scenario grouping strategy. Nevertheless, reducing the size of the individual subproblems does not necessarily translate into a reduction in the overall computational effort, especially when a large number of subproblems must be solved.

Second, an important aspect concerns the representation of the underlying stochastic process. While bounding techniques based on stochastic dominance can be applied directly to continuous probability distributions to construct discrete approximations, refinement chain approaches operate on a discrete representation of uncertainty. Consequently, when the underlying stochastic process is continuous, the application of scenario grouping techniques requires a preliminary discretization step. In practice, however, in large-scale stochastic optimization problems, uncertainty is typically represented by a finite set of scenarios, even when the underlying probability distributions are continuous. Therefore, stochastic dominance-based approximations are also often constructed starting from a discrete representation of uncertainty, as illustrated in the present case study. In this respect, the quality of the scenario representation constitutes an additional aspect to be considered when assessing the quality of the resulting bounds, regardless of the bounding technique employed.

Third, the applicability of specific bounding techniques may depend on the structural properties of the stochastic optimization problem. While stochastic dominance-based schemes rely on monotonicity or convexity properties with respect to the uncertain parameters, refinement chain approaches do not require such properties. This represents an advantage of the latter approaches, particularly in the context of multi-stage mixed-integer stochastic programming, where the presence of integer recourse variables may compromise the convexity properties required to guarantee the validity of bounds based on convex-order stochastic dominance.

Overall, these considerations suggest that no single bounding technique can be identified a priori as the most effective. The choice of method should therefore account for the structural characteristics of the stochastic optimization problem, the representation of the underlying uncertainty, and the desired balance between bound quality and computational effort.

\section{Further developments in bounding techniques}
\label{sec_further_developments}

Although bounding techniques have been extensively investigated in the stochastic programming literature, recent contributions have extended their applicability to other frameworks for optimization under uncertainty. Further developments have also addressed more complex decision-making structures, such as multi-horizon problems and stochastic programs with decision-dependent uncertainty, as well as the integration of bounding techniques with decomposition methods for solving large-scale optimization problems.

In the context of distributionally robust optimization, \cite{BayMagFacYan2024} developed bounding techniques for multi-stage mixed-integer distributionally robust optimization problems. By exploiting scenario grouping and ambiguity set approximations, the authors derive lower bounds on the optimal objective value for different classes of $\phi$-divergences and Wasserstein distance. The proposed methodology extends scenario-based bounding approaches to a setting in which uncertainty arises not only from the realization of random parameters but also from ambiguity in their underlying probability distributions.

Another recent research direction considers stochastic programming problems involving decision-dependent uncertainty, where the probability distribution or the information structure of the uncertain parameters depends on the decisions themselves. In this setting, \cite{MagRomSpi2026} investigated lower bounds for two-stage stochastic programs with decision-dependent uncertainty. The proposed approach exploits refinement chains of scenarios to construct tractable lower bounds on the optimal objective value. This contribution extends classical bounding principles to stochastic optimization problems in which the uncertainty is endogenous.

Bounding techniques have also been investigated in the context of multi-horizon stochastic optimization, which combines strategic decisions made over a long-term planning horizon with operational decisions taken at a finer temporal scale. Building on the multi-horizon framework of \cite{kaut2014multi}, \cite{MaggioniAlleviTomasgard2020}  extended classical stochastic programming bounds and information measures to account for the different decision-making levels. In particular, the authors introduce multi-horizon extensions of the expected value and wait-and-see problems, allowing the impact of uncertainty on strategic and operational decisions to be assessed separately. More recently, \cite{micheli2026boundsmultihorizonstochasticoptimization} extended these results by developing additional techniques for bounding the optimal objective value of multi-horizon stochastic programs.

Finally, another research direction concerns the integration of bounding techniques with decomposition algorithms, with the aim of improving the computational tractability of large-scale stochastic optimization problems. In particular, \cite{hewitt2026novellshapedrefinementchain} introduced an L-shaped refinement chain cuts method for two-stage stochastic programs, combining the hierarchical structure of scenario refinement chains with the classical L-shaped decomposition framework (see \cite{BirLou1988}). At each refinement level, scenarios are organized into subgroups, and the corresponding recourse functions are represented through subgroup-specific Benders cuts. The proposed framework generalizes the classical single-cut and multi-cut formulations and establishes convergence properties at each refinement level.

\section{Conclusions} \label{sec_conclusions}
In this paper, we have reviewed techniques for deriving lower and upper bounds on the optimal objective value of stochastic optimization problems. These techniques play an important role in large-scale optimization under uncertainty, where the number of scenarios and the presence of multiple decision stages can make exact solution approaches computationally challenging.

We have discussed the main theoretical foundations of bounding techniques, starting from the generalized moment problem and examining distributional and functional approximation approaches and their connections. We have also considered scenario-based approaches that exploit scenario grouping and refinement chains to construct computationally tractable subproblems. Throughout the discussion, particular attention has been devoted to the theoretical properties of the resulting bounds, the relationships among different bounding techniques, and the trade-off between bound quality and computational effort.

Building on these classical approaches, we have examined more recent developments that extend bounding methodologies to increasingly complex optimization settings, as well as their integration with decomposition algorithms. Illustrative examples and computational experiments on a multi-stage inventory management problem have complemented the theoretical discussion. In particular, the computational results have highlighted that the effectiveness of a bounding technique depends not only on its ability to reduce problem size but also on how the resulting computational effort translates into improvements in bound quality.

Several open research questions emerge from the methodologies discussed in this review. One promising direction concerns the extension of existing bounding techniques to more general stochastic optimization settings. In particular, extending functional approximation approaches to multi-stage stochastic programming and investigating the use of stochastic dominance relations to derive bounds under decision-dependent uncertainty represent interesting methodological challenges. Another important direction concerns the integration of bounding techniques with decomposition algorithms, including stochastic dual dynamic programming (see \cite{pereira1991multi}) and progressive hedging (see \cite{RockWets1991}). In this context, further research could investigate how bounding techniques can be exploited to accelerate convergence and improve computational performance.

\backmatter

\bmhead{Acknowledgements}
The authors acknowledge  Gruppo Nazionale per il Calcolo Scientifico (GNCS-INdAM) for the support.

\section*{Declarations}

\bmhead{Competing Interests} The authors declare that they have no conflict of interest.

\bibliography{Bounds_bibliography}

\clearpage
\newpage
\begin{appendices}

\renewcommand{\theHequation}{appendix.\thesection.\arabic{equation}}

\section{Inventory management problem} \label{app:inventory}

\subsection{Problem definition and mathematical formulation} \label{sec_numerical_example_pbdefinition}

We consider a manufacturing system in which a single product is produced using machinery with limited production capacity over a finite planning horizon $\mathcal{T}=\{0,\ldots,T\}$. Production decisions are made sequentially over the periods $t\in\{0,\ldots,T-1\}$, as new information on product demand becomes available. At each production period, the manufacturer decides whether to activate the machinery and, if activated, the quantity to produce. The machinery has a maximum production capacity $c$, and its activation in period $t\in\{0,\ldots,T-1\}$ incurs a fixed start-up cost $k_t$, in addition to a unit production cost $m_t$. Product demand is uncertain and represented by a finite set of scenarios $\mathcal{S}$, with associated probabilities $p^s>0$, $s\in\mathcal{S}$, satisfying $\sum_{s\in\mathcal{S}}p^s=1$. We denote by $\xi_{t}^s$ the demand realized in period $t\in\{1,\ldots,T\}$ under scenario $s\in\mathcal{S}$. Each scenario is therefore characterized by a demand vector $\bm{\xi}^s=(0,\xi_{1}^s,\ldots,\xi_{T}^s)$. Consistently with the notation introduced in Section~\ref{sec_multistage_bounds}, we denote by $\bm{\xi}_{[t]}^s=(0,\xi_{1}^s,\ldots,\xi_{t}^s)$ the demand history observed up to period $t\in\{1,\ldots,T\}$ under scenario $s\in\mathcal{S}$. At the initial decision stage, i.e., at $t=0$, before any demand realization is observed, the manufacturer determines the production quantity $x_0\geq 0$ and the binary machinery activation variable $y_0\in\{0,1\}$. At each subsequent production period $t\in\{1,\ldots,T-1\}$, the corresponding decisions are represented by the continuous variables $x^{s}_{t}\geq 0$ and the binary variables $y^s_t\in\{0,1\}$, respectively, for each scenario $s\in\mathcal{S}$. Production is allowed only when the machinery is activated and cannot exceed its maximum capacity. The quantity produced in each period contributes to the inventory available to satisfy demand in the following period. Given an initial inventory level $\sigma_0^+$, the available stock evolves according to production decisions and realized demand. Any surplus is carried forward to subsequent periods, as represented by the nonnegative inventory variables $\sigma^{+,s}_{t}$, incurring a unit holding cost $h_t$. Conversely, any shortage can be covered through external procurement, represented by the nonnegative variables $\sigma^{-,s}_{t}$, at a unit cost $e_t$. External procurement is assumed to be more expensive than internal production and ensures that demand can always be satisfied.

The objective is to determine a production and inventory management policy that minimizes the expected net cost over the planning horizon. The total cost includes manufacturing costs, fixed machinery start-up costs, external procurement costs, and inventory holding costs. These costs are offset by revenues generated from satisfying customer demand, with unit selling price $r_t$ in period $t\in\{1,\ldots,T\}$, and by the residual value $v$ of each unit remaining in inventory at the end of the planning horizon.

Therefore, the resulting multi-stage mixed-integer stochastic programming formulation is given by:

\begin{subequations}\label{eq:inventory}

\begin{equation}
\begin{aligned}
\min \quad &
m_0 x_0 + k_0 y_0 + h_0 \sigma_0^+
\\
&+
\sum_{s\in\mathcal{S}} p^s
\Bigg[
\sum_{t=1}^{T-1}
\left(
m_t x^{s}_{t}
+
k_t y^{s}_{t}
+
h_t \sigma^{+,s}_{t}
\right)
+
\sum_{t=1}^{T}
\left(
e_t \sigma^{-,s}_{t}
-
r_t \xi^s_{t}
\right)
-
v\sigma^{+,s}_{T}
\Bigg]
\end{aligned}
\label{eq:inventory_obj}
\end{equation}

\begin{align}
\text{s.t.}\quad
&
x_0+\sigma_0^+-\xi^{s}_{1}
=
\sigma^{+,s}_{1}-\sigma^{-,s}_{1}
&& \forall s\in\mathcal{S}
\label{eq:inventory_balance0}
\\
&
x^{s}_{t-1}+\sigma^{+,s}_{t-1}-\xi^{s}_{t}
=
\sigma^{+,s}_{t}-\sigma^{-,s}_{t}
&& \forall s\in\mathcal{S},\
t=2,\ldots,T
\label{eq:inventory_balance}
\\
&
x_0\leq c y_0
\label{eq:inventory_capacity0}
\\
&
x^{s}_{t}\leq c y^{s}_{t}
&& \forall s\in\mathcal{S},\
t=1,\ldots,T-1
\label{eq:inventory_capacity}
\\
&
(x^{s}_{t},y^{s}_{t})=(x^{s'}_t,y^{s'}_{t})
&&
\begin{aligned}
&\forall t=1,\ldots,T-1,\\[-2pt]
& s,s'\in\mathcal{S}:
\bm{\xi}_{[t]}^s=\bm{\xi}_{[t]}^{s'}
\end{aligned}
\label{eq:inventory_NAC1}
\\
&
(\sigma^{+,s}_{t},\sigma^{-,s}_{t})
=
(\sigma^{+,s'}_{t},\sigma^{-,s'}_{t})
&&
\begin{aligned}
&\forall t=1,\ldots,T,\\[-2pt]
& s,s'\in\mathcal{S}:
\bm{\xi}_{[t]}^s=\bm{\xi}_{[t]}^{s'}
\end{aligned}
\label{eq:inventory_NAC2}
\\
&
x_0\geq 0,\quad y_0\in\{0,1\}
\label{eq:inventory_domain0}
\\
&
x^{s}_{t}\geq 0,\quad y^{s}_{t}\in\{0,1\}
&& \forall s\in\mathcal{S},\
t=1,\ldots,T-1
\label{eq:inventory_domain1}
\\
&
\sigma^{+,s}_{t},\sigma^{-,s}_{t}\geq 0
&& \forall s\in\mathcal{S},\
t=1,\ldots,T.
\label{eq:inventory_domain2}
\end{align}

\end{subequations}

The objective function \eqref{eq:inventory_obj} minimizes the sum of the deterministic first-stage costs and the expected net cost over the subsequent stages. Constraints \eqref{eq:inventory_balance0}--\eqref{eq:inventory_balance} describe the inventory dynamics for each period and scenario, ensuring that demand is satisfied through available inventory, internal production, or external procurement. Constraints \eqref{eq:inventory_capacity0}--\eqref{eq:inventory_capacity} link production quantities to machinery activation decisions, ensuring that production is allowed only when the machinery is activated and does not exceed its maximum capacity.

Constraints \eqref{eq:inventory_NAC1}--\eqref{eq:inventory_NAC2} are the non-anticipativity constraints (see \eqref{eq:nonanticipativity}). They ensure that production, machinery activation, inventory, and external procurement decisions coincide for scenarios sharing the same demand history up to the corresponding period. The initial production and machinery activation decisions are common to all scenarios by construction, since they are made before any uncertainty is observed. Finally, constraints \eqref{eq:inventory_domain0}--\eqref{eq:inventory_domain2} specify the domains of the continuous and binary decision variables.

\subsection{Instance generation and problem data} \label{sec_numerical_example_setting}

The problem data are inspired by those presented in \cite{BayMagFacYan2024} and \cite{MagCavFac2026}. We consider a three-stage mixed-integer inventory management problem with planning horizon $\mathcal{T}=\{0,1,2\}$. The maximum production capacity is set to $c=50$ units per period, the initial inventory to $\sigma_0^+=10$ units, and the unit residual inventory value to $v=2$. Demand in both periods ($t=1,2$) is generated independently by scaling a $\operatorname{Beta}(2,5)$ random variable to the interval $[10,60]$, i.e.:
\begin{equation*}
    \xi_t=10+50\eta_t, \qquad \eta_t\sim\operatorname{Beta}(2,5), \quad t=1,2.
\end{equation*}

The scenario tree is generated according to a branching structure $(64,128)$, resulting in $64$ demand realizations at the second stage, each followed by $128$ demand realizations at the third stage. The resulting $|\mathcal{S}|=8192$ scenarios are assumed to be equiprobable, with $p^s=1/|\mathcal{S}|$ for each $s\in\mathcal{S}$.

The time-dependent manufacturing, machinery activation, holding, external procurement, and selling price parameters are reported in Table~\ref{tab:inventory_parameters}.

\begin{table}[htbp]
\centering
\caption{Time-dependent parameters of the inventory management problem \eqref{eq:inventory}.}
\label{tab:inventory_parameters}
\begin{tabular}{lccc}
\hline
Parameter & $t=0$ & $t=1$ & $t=2$ \\
\hline
Manufacturing cost $m_t$ & 3.5 & 3.6 & $-$ \\
Start-up cost $k_t$ & 50 & 50 & $-$ \\
Holding cost $h_t$ & 2.0 & 1.9 & $-$ \\
External procurement cost $e_t$ & $-$ & 8.0 & 7.5 \\
Selling price $r_t$ & $-$ & 10.7 & 10.5 \\
\hline
\end{tabular}
\end{table}

\subsection{Detailed computational results} \label{sec_detailed_numerical_results}

This appendix reports the detailed computational results for the case study discussed in Section~\ref{sec_numerical_example}.

\begin{table}[htbp]
\centering
\caption{Lower and upper bounds obtained through the scenario refinement chain approach.}
\label{tab:refinement_results}
\small
\begin{tabular}{ccccccc}
\hline
\multirow{2}{*}{Level $j$}
& Group & Number of & \multicolumn{2}{c}{Lower bound} & \multicolumn{2}{c}{Upper bound} \\
& size & groups & Dev. (\%) & Time (s) & Dev. (\%) & Time (s) \\
\hline
9 & 8192 & 1 & 0 & 8.36 & 0 & 8.47 \\

8 & 4096 & 2 & $-$0.013 & 8.66 & $<0.001$ & 9.68 \\

7 & 2048 & 4 & $-$0.025 & 13.06 & $<0.001$ & 14.35 \\

6 & 512 & 16 & $-$0.178 & 11.01 & 0.0017 & 19.30 \\

5 & 128 & 64 & $-$1.116 & 8.79 & 0.0024 & 42.51 \\

4 & 32 & 256 & $-$2.842 & 9.54 & $<0.001$ & 151.82 \\

3 & 8 & 1024 & $-$4.838 & 16.88 & $<0.001$ & 558.02 \\

2 & 2 & 4096 & $-$8.387 & 56.31 & $<0.001$ & 2207.64 \\

1 & 1 & 8192 & $-$11.985 & 104.82 & $<0.001$ & 4442.33 \\
\hline
\end{tabular}
\end{table}

\begin{table}[htbp]
\centering
\caption{Results obtained through first-order stochastic dominance.}
\label{tab:fsd_results}
\small
\begin{tabular}{cccccc}
\hline
\multirow{2}{*}{Tree}& \multirow{2}{*}{Scenarios}& \multicolumn{2}{c}{Lower bound}& \multicolumn{2}{c}{Upper bound} \\
& & Dev. (\%) & Time (s) & Dev. (\%) & Time (s) \\
\hline
$T_{5,5}$     & 20 & $-$25.005 & 0.013 & 26.285 & 0.015 \\

$T_{10,10}$   & 61 & $-$12.514 & 0.017 & 12.927 & 0.018 \\

$T_{15,15}$   & 114 & $-$8.500 & 0.023 & 8.461 & 0.022 \\

$T_{20,20}$   & 195 & $-$6.394 & 0.031 & 6.327 & 0.030 \\

$T_{30,30}$   & 350 & $-$4.089 & 0.046 & 4.392 & 0.045 \\

$T_{40,40}$   & 628 & $-$3.500 & 0.093 & 2.861 & 0.073 \\

$T_{60,60}$   & 1115 & $-$2.180 & 0.162 & 2.060 & 0.151 \\

$T_{80,80}$   & 1592 & $-$1.666 & 0.254 & 1.514 & 0.217 \\

$T_{100,100}$ & 2151 & $-$1.218 & 0.286 & 1.326 & 0.280 \\

$T_{120,120}$ & 2622 & $-$1.204 & 0.362 & 0.916 & 0.359 \\

$T_{160,160}$ & 3370 & $-$0.799 & 0.438 & 0.791 & 0.432 \\

$T_{200,200}$ & 3966 & $-$0.640 & 0.651 & 0.632 & 0.582 \\
\hline
\end{tabular}
\end{table}

\begin{table}[htbp]
\centering
\caption{Results obtained through convex-order stochastic dominance.}
\label{tab:cxd_results}
\small
\begin{tabular}{ccccccc}
\hline
\multirow{2}{*}{Tree} & \multicolumn{3}{c}{Lower approximation
} & \multicolumn{3}{c}{Upper approximation} \\
& Scenarios & Dev. (\%) & Time (s) & Scenarios & Dev. (\%) & Time (s) \\
\hline
$T_{5,5}$ & 20   & $-$0.603 & 0.014 & 30   & 0.605 & 0.014 \\

$T_{10,10}$ & 61   & $-$0.209 & 0.017 & 79   & 0.174 & 0.019 \\

$T_{15,15}$ & 114  & $-$0.095 & 0.023 & 142  & 0.067 & 0.026 \\

$T_{30,30}$ & 350  & $-$0.012 & 0.043 & 469  & 0.039 & 0.059 \\

$T_{40,40}$ & 628  & $-$0.012 & 0.079 & 801  & 0.011 & 0.119 \\

$T_{60,60}$ & 1115 & $-$0.004 & 0.157 & 1510 & 0.005 & 0.213 \\

$T_{100,100}$ & 2151 & $-$0.0006 & 0.271 & 3481 & 0.002 & 0.481 \\
\hline
\end{tabular}
\end{table}

\end{appendices}

\end{document}